\documentclass[hidelinks,onefignum,onetabnum]{siamart220329}

\usepackage{amssymb}
\usepackage{mathrsfs}
\usepackage{bm}
\usepackage{booktabs}
\usepackage{cite}
\usepackage{placeins}

\usepackage{lipsum}
\usepackage{amsfonts}
\usepackage{graphicx}
\usepackage{epstopdf}
\usepackage{algorithmic}
\ifpdf
  \DeclareGraphicsExtensions{.eps,.pdf,.png,.jpg}
\else
  \DeclareGraphicsExtensions{.eps}
\fi

\newsiamremark{remark}{Remark}
\newsiamremark{hypothesis}{Hypothesis}
\crefname{hypothesis}{Hypothesis}{Hypotheses}
\newsiamthm{claim}{Claim}

\headers{EMI discretization and BDDC}{EMI discretization and BDDC}
\title{Mixed finite element discretizations and BDDC preconditioners for the extracellular--membrane--intracellular model
}

\author{ Hanyu Chu 
  \thanks{School of Mathematics, Yangzhou University,
Yangzhou 225002, China
(\email{hychu@yzu.edu.cn}). This work was supported by the MICROCARD-2 project (project ID 101172576). The project is supported by the EuroHPC Joint Undertaking and its members (including top-up funding by ANR, BMBF, and Ministero dello sviluppo economico). Funded by the European Union. Views and opinions expressed are however those of the author(s) only and do not necessarily reflect those of the European Union or EuroHPC. Neither the European Union nor EuroHPC can be held responsible for them.}
\and Miroslav Kuchta \thanks{Department of Numerical Analysis and Scientific Computing, Simula Research Laboratory, Oslo, 0164 Norway (\email{miroslav@simula.no}).
This work was supported by the MICROCARD-2 project (project ID 101172576).
}
\and Luca Franco Pavarino
\thanks{Dipartimento di Matematica, Università degli Studi di Pavia, Via Ferrata 5, 27100, Pavia, Italy (\email{luca.pavarino@unipv.it}).
This work was supported by the MICROCARD-2 project (project ID 101172576). }
\and Stefano Zampini
\thanks{Computing Research Center, King Abdullah University of Science and Technology, Thuwal 23955, Saudi Arabia (\email{stefano.zampini@kaust.edu.sa}).}
}

\NewDocumentCommand{\dgalext}{m}{\sbox0{\mathsurround=0pt
    $\left\{\vphantom{#1}\right.\kern-\nulldelimiterspace$}\sbox2{\{}\ifdim\ht0=\ht2
    \{\kern-.45\wd2 \{#1\}\kern-.45\wd2 \}\else
  \fi
}

\NewDocumentCommand{\dgalx}{om}{\sbox0{\mathsurround=0pt$#1\{$}\sbox2{\{}\ifdim\ht0=\ht2
    \{\kern-.45\wd2 \{#2\}\kern-.45\wd2 \}\else
    \mathopen{#1\{\kern-.5\wd0 #1\{}
    #2
    \mathclose{#1\}\kern-.5\wd0 #1\}}
  \fi
}
\usepackage{subfigure}

\usepackage{multirow}
\graphicspath{{fig/}{fig/mesh/}}

\newcommand{\avg}[1]{\left\langle #1 \right\rangle}
\newcommand{\jump}[1]{[\![ #1 ]\!]}

\begin{document}
\maketitle
\begin{abstract}
The extracellular--membrane--intracellular (EMI) model couples intracellular and extracellular conduction through dynamic membrane conditions.
We compare two mixed schemes for the current density and bulk potential with a three-field scheme that retains the membrane potential as a Lagrange multiplier.
All three use lowest-order Raviart--Thomas elements and piecewise-constant potentials.
One two-field scheme uses the jump of the previous bulk potential as the membrane datum.
In our tests, its flux and bulk-potential errors grow as the time step decreases at fixed mesh size.
The other two-field scheme uses the time derivative of the constitutive relation.
We show that it reproduces both bulk fields of the three-field scheme at every step if the initial flux is compatible with the initial membrane potential.
The three-field scheme exhibits first-order spatial convergence.
For the resulting saddle-point system, we construct a balancing domain decomposition by constraints (BDDC) preconditioner whose averaging preserves local current balance and the membrane constraint. After eliminating interior unknowns and under stated regularity and trace-compatibility assumptions, we prove an effective condition number bound of $C(1+\log(H/h))^2$ on a benign quotient space, with $C$ independent of the time-step size, the number of subdomains, and conductivity jumps. Two- and three-dimensional experiments confirm robustness to mesh refinement, subdomain count, time steps from $10^{-6}$ to $0.05$, and conductivity contrasts exceeding $10^{6}$. Weak-scaling tests on a synthetic three-dimensional cell monolayer with up to 16384 MPI processes show that adaptive coarse spaces keep iteration counts moderate and that three-level BDDC substantially reduces setup and solve times at scale.
\end{abstract}



\section{Introduction}\label{sec:introduction}

The propagation of electrical signals in cardiac tissue is governed by the interplay among intracellular conduction, membrane dynamics, and the surrounding extracellular medium. At the tissue level, homogenization-based bidomain and monodomain models provide effective descriptions~\cite{sundnes2006computing,potse2006comparison,CPS2014}, but they do not resolve individual cell boundaries or the geometry of the extracellular spaces separating adjacent cells.
Cell-resolved models are needed when such microscopic features matter; for instance, B{\'e}cue et al. \cite{becue2017three} and Tveito et al.~\cite[Sec.~3.5]{tveito2017cell} studied how the distribution of ionic channels along the cell membrane affects conduction velocity in an array of cardiac cells.

In the extracellular--membrane--intracellular (EMI) model, the intracellular and extracellular compartments are treated as separate conducting domains, which are coupled through their membranes~\cite{2013Computationally}.
The electric potential $p$ satisfies an elliptic equation in each compartment, and its jump $\jump{p}$ across a membrane equals the transmembrane voltage up to a sign fixed by the membrane orientation (see \cref{sec:formulations}).
Current balance requires continuity of the normal component of the electric current density $\bm u$ across each membrane, and a dynamic interface condition relates the membrane current to capacitive charging and ionic currents.
The operator-splitting scheme of J{\ae}ger et al.~\cite[Sec.~4.2.1]{jaeger2021splitting} first solves local ordinary differential equations on the membranes to update the membrane potential and the ionic state variables.
The updated membrane potential then provides initial data for a PDE step that couples intracellular and extracellular conduction through the capacitive interface condition.
We study this linear PDE subproblem with time-independent conductivities and prescribed membrane source terms.

A range of discretization strategies has been proposed for EMI problems. Finite difference and mortar finite element schemes are discussed, e.g., in~\cite{2013Computationally,becue2017three,tveito2017cell}; conforming finite element analysis is presented in~\cite{fokoue2023numerical}, discontinuous Galerkin methods in~\cite{masri2024discontinuous}, finite volume schemes in~\cite{10.1007/978-3-031-40864-9_18}, and boundary element methods in~\cite{de2024boundary}.
Solvers for EMI discretizations include algebraic multigrid methods~\cite{budivsa2024algebraic,centofanti2025parallel} and domain decomposition preconditioners~\cite{huynh2023convergence,mai2026cmame}.
In particular, BDDC methods have been developed and analyzed for composite discontinuous Galerkin discretizations of the primal EMI problem~\cite{huynh2023convergence}, including a three-dimensional analysis~\cite{Gobel2026sisc}.

Our main motivation for a mixed formulation is exact local conservation of electric current.
Computing the current density alongside the potential gives normal currents that are continuous across element faces and a net outward current that balances the prescribed source in each element~\cite{RT1977}, while the potential may still jump across a membrane.
For a given membrane datum, Kuchta et al.~\cite[Secs.~5.3 and~5.5]{kuchta2021emi}
obtained identical bulk solutions with two- and three-field mixed discretizations
in single-step tests. We investigate how the choice of membrane data passed
to the next time step affects this agreement.
Tveito et al.~\cite[Secs.~2.3.3 and~3.3.2]{tveito2017cell} kept the membrane potential as a third unknown and observed that their linear solver required more iterations as the number of cells increased.
The divergence constraint and the membrane coupling produce a symmetric indefinite system whose behavior depends on the mesh, the conductivity distribution, and the time step, and resolving the bulk and membrane geometry introduces many unknowns that must be solved for repeatedly during time integration.
A scalable preconditioner that is robust with respect to these parameters is therefore essential.

Balancing domain decomposition by constraints (BDDC) combines local subdomain solves with a coarse correction determined by selected interface constraints.
For $H(\operatorname{div})$ problems discretized with Raviart--Thomas elements, Oh et al.~\cite{Oh2018} developed BDDC methods with deluxe scaling and adaptive selection of primal constraints.
For mixed saddle-point problems, one option is hybridization, which eliminates the bulk unknowns locally: for porous-media flow, Tu~\cite{tu2007} constructed a BDDC preconditioner for the resulting positive definite interface system in pressure-trace Lagrange multipliers, and this approach was extended to mixed-hybrid problems with combined mesh dimensions in~\cite{sistek2015}.
A hybrid formulation of EMI could likewise use traces of the electric potential as interface unknowns.
Another option treats the coupled saddle-point problem directly through a constrained, divergence-free benign subspace~\cite{Tu2005}; multilevel variants with adaptive coarse spaces were developed in~\cite{zampini2017multilevel}.
For virtual element discretizations, numerical tests show that adaptive BDDC is robust to large coefficient jumps in mixed elliptic problems~\cite{dassi2022robust} and in the three-dimensional Stokes equations~\cite{bevilacqua2024bddc}.

The main novel contributions of this work are the following.

i) We compare two perturbed Darcy-type schemes (formulations~I and~II) with a three-field scheme (formulation~III) using lowest-order Raviart--Thomas fluxes and piecewise-constant potentials.
For formulation~I, which uses the jump of the previous bulk potential, we observe larger flux and bulk-potential errors as the time step decreases at fixed mesh size.
We derive formulation~II by differentiating the constitutive relation in time and show that it reproduces the bulk solution of formulation~III at every step if the initial flux satisfies the discrete constitutive relation for the same initial membrane potential.
We observe first-order spatial convergence for formulation~III.

ii) For formulation~III, we extend the benign-subspace BDDC approach to the globally $H(\operatorname{div})$-conforming EMI discretization. After local elimination of subdomain-interior fluxes and zero-mean potentials, the interface problem still contains the normal fluxes, the subdomain potential averages, and the membrane multipliers. The preconditioner is therefore built for this coupled interface saddle-point system rather than for a multiplier Schur complement alone. It uses flux-average primal constraints and coefficient-dependent pointwise scaling, and its averaging preserves both the local current balance and the membrane constraint.

iii) For partitions in which each cell forms a single subdomain, and under the regularity and trace-compatibility hypotheses of \cref{thm:bddc_bound}, we prove an effective condition number bound of $C(1+\log(H/h))^2$ on a benign quotient space. Here $H$ and $h$ denote the computational-subdomain and fine-mesh sizes, and $C$ is independent of $h$, $H$, the number of subdomains, the time-step size, and the conductivity jumps.

iv) We confirm this behavior numerically in two and three dimensions under mesh refinement, increasing subdomain counts, time steps from $10^{-6}$ to $0.05$, and conductivity contrasts exceeding $10^{6}$. Going beyond the setting of the analysis, we partition a synthetic three-dimensional cell monolayer independently of the cell boundaries and use deluxe scaling with adaptive coarse spaces (see \cref{rem:deluxe_adaptive}) to compare the weak scaling of two- and three-level BDDC on up to 16384 MPI processes.

This paper is organized as follows. \Cref{sec:formulations} introduces the EMI model, compares the three mixed formulations, and establishes the equivalence of formulations~II and~III.
\Cref{sec:solvers} develops the BDDC preconditioner and its condition number analysis.
\Cref{sec:num} presents numerical experiments in two and three dimensions, and conclusions are given in the last section.

\section{Weak formulations}\label{sec:formulations}
We recall the EMI equations and compare three mixed formulations.
Formulation~I uses the jump of the previous bulk potential as its membrane
datum, formulation~II uses the previous bulk flux and potential in volume
integrals, and formulation~III advances the membrane potential as an
independent unknown.

\subsection{Model problem and preliminaries}\label{sec:preliminaries}
In the cell-based EMI model of Tveito et al.~\cite{tveito2017cell}, the outward
current density across a cell membrane is $C_m\partial_t v+I_{\mathrm{ion}}(v,s)$.
Here $v$ is the intracellular potential relative to the extracellular potential,
$s$ denotes the ionic state variables, and $C_m$ is the capacitance per unit area.
The splitting scheme of J{\ae}ger et al.~\cite[Sec.~4.2.1]{jaeger2021splitting}
first solves $C_m\partial_t v=-I_{\mathrm{ion}}(v,s)$ and $\partial_t s=F(v,s)$
locally. The updated voltage supplies the initial membrane potential for the PDE step,
in which the electric potentials
$p_i:\Omega_i\times(0,T)\rightarrow\mathbb{R}$ satisfy
\begin{subequations}\label{eq:emi_primal}
  \begin{align}
    \label{eq:emi_vol}
    -\nabla\cdot(\kappa_i\nabla p_i) &= 0 &\mbox{ in }\Omega_i,\\
    \label{eq:emi_flux}
    -\kappa_i\nabla p_i\cdot \bm\nu_i  -\kappa_j\nabla p_j\cdot \bm\nu_j &= 0 &\mbox{ on }\Gamma_{ij},\\
    \label{eq:emi_robin}
    -\kappa_i\nabla p_i\cdot \bm\nu_i - \partial_t \jump{p}_{ij} - f_{ij} &= 0 &\mbox{ on }\Gamma_{ij},\\
    -\kappa_0\nabla p_0\cdot \bm\nu_0 &= 0 &\mbox{ on }\partial\Omega.
  \end{align}
\end{subequations}

\begin{figure}[ht]
    \centering
    \includegraphics[width=0.33\textwidth]{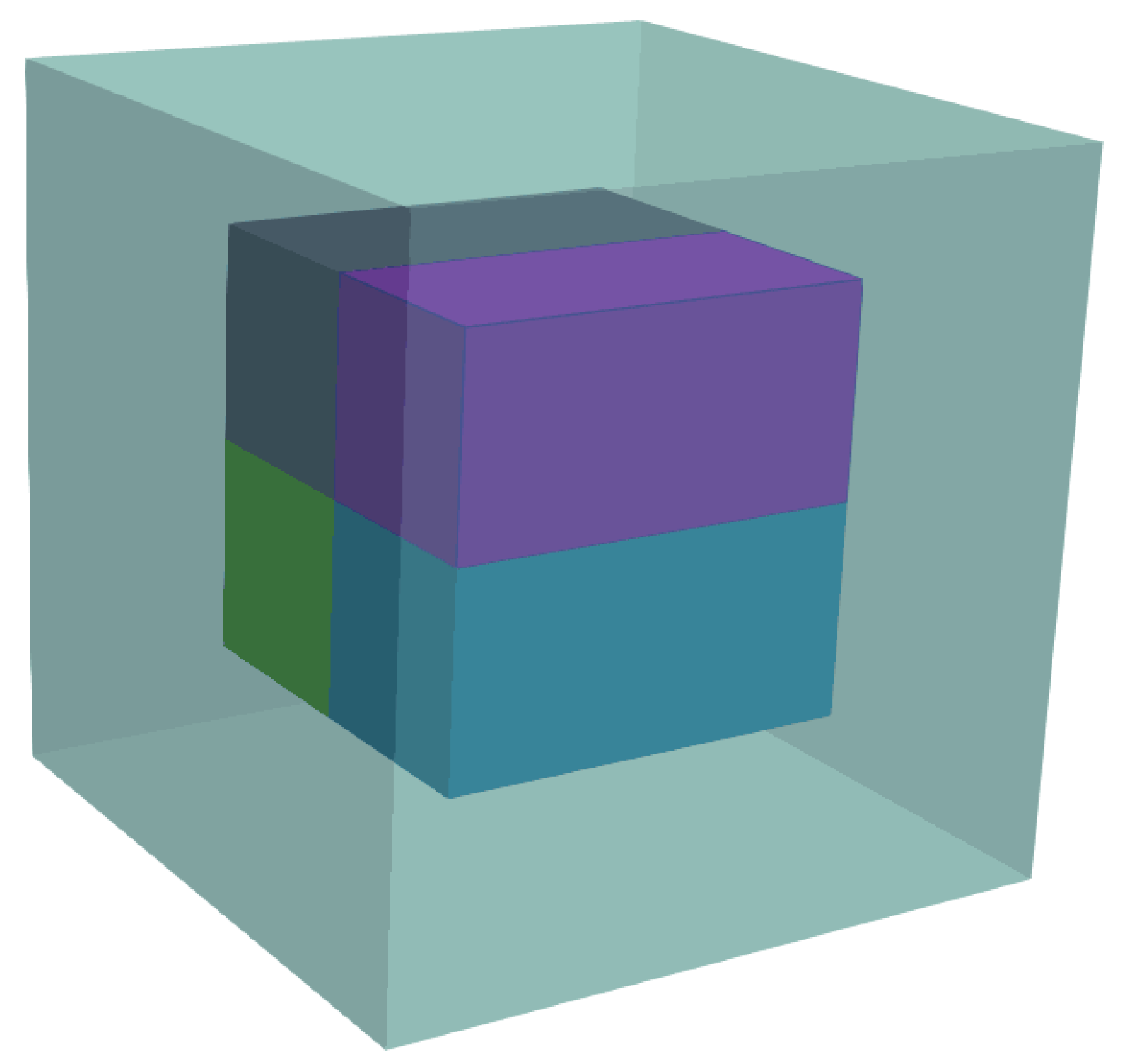}
    \caption{A sketch of the domains and interfaces in the linear EMI system.
    The four differently colored inner blocks represent individual cells, and the
    surrounding translucent region represents the extracellular compartment~$\Omega_0$.}
    \label{fig:emi_domains}
\end{figure}

The model consists of $N$ intracellular cells embedded in an extracellular
compartment~$\Omega_0$. The resulting $N+1$ physical subdomains are indexed
throughout the paper by $i=0,\cdots,N$. We assume that $\Omega\subset\mathbb R^d$ is a bounded, connected Lipschitz domain and that its compartments $\Omega_i$ are non-overlapping Lipschitz domains. Their interfaces are $\Gamma_{ij}=\partial\Omega_i\cap\partial\Omega_j$,
$0\leq i<j\leq N$. For each such interface, let $\bm\nu_i$ denote the outward unit normal to $\Omega_i$ on $\Gamma_{ij}$, and define the jump
$\jump{p}_{ij}=p_i|_{\Gamma_{ij}}-p_j|_{\Gamma_{ij}}$. The functions $f_{ij}$ appearing in \eqref{eq:emi_robin} are given time-dependent source terms.
The electrical conductivity in $\Omega_i$ is $\kappa_i > 0$, which is assumed to be independent of time.
Only the extracellular compartment $\Omega_0$ meets the outer boundary
$\partial\Omega$, which is distinct from the membrane skeleton
$\Gamma=\bigcup_{0\leq i<j\leq N}\Gamma_{ij}$.
The compartment closures cover $\overline\Omega$:
$\overline\Omega=\bigcup_{i=0}^{N}\overline{\Omega_i}$.
The system is equipped with suitable initial conditions.
An illustration of the domains and interfaces is shown in Figure~\ref{fig:emi_domains}.

The electric current densities $\bm u_i=-\kappa_i\nabla p_i$, also referred to as fluxes, satisfy the equivalent first-order system
\begin{subequations}\label{eq:emi_mixed_local}
  \begin{align}
    \label{eq:emi_mixed_ibp}
    \kappa^{-1}_i\bm u_i +\nabla p_i &= 0 &\mbox{ in }\Omega_i,\\
    \nabla\cdot \bm u_i &= 0 &\mbox{ in }\Omega_i,\\
    \bm u_i\cdot \bm\nu_i  + \bm u_j \cdot \bm\nu_j &= 0 &\mbox{ on }\Gamma_{ij},\\
    \label{eq:emi_mixed_robin}
    \bm u_i\cdot\bm\nu_i - \partial_t \jump{p}_{ij} - f_{ij} &= 0 &\mbox{ on }\Gamma_{ij},\\
    \bm u_0 \cdot \bm\nu_0 &= 0 &\mbox{ on }\partial\Omega.
  \end{align}
\end{subequations}
On each open membrane interface $\Gamma_{ij}$ with $i<j$, set $\bm\nu=\bm\nu_i$. For $\bm v\in H(\operatorname{div},\Omega)$, let $\bm v_i=\bm v|_{\Omega_i}$. Its oriented normal trace is defined by
\[
\avg{\bm v\cdot\bm\nu}_{ij}
:=\frac12(\bm v_i\cdot\bm\nu_i-\bm v_j\cdot\bm\nu_j)
=\bm v_i\cdot\bm\nu_i=-\bm v_j\cdot\bm\nu_j,
\]
where the equalities are understood in the sense of distributions on $\Gamma_{ij}$. We employ the spaces
\[
\begin{gathered}
\varLambda:=L^2(\Gamma)=
\prod_{\substack{0\le i<j\le N\\|\Gamma_{ij}|>0}}L^2(\Gamma_{ij}),
\qquad Q:=L_0^2(\Omega),\\
V:=\bigl\{\bm v\in H_0(\operatorname{div},\Omega)
: \avg{\bm v\cdot\bm\nu}\in\varLambda\bigr\}.
\end{gathered}
\]
Here, $H_0(\operatorname{div},\Omega)$ enforces zero normal flux on $\partial\Omega$. As in \cite{kuchta2021emi}, we require the normal trace to lie in $L^2(\Gamma)$ so that the products of normal traces in the membrane integrals are well defined. Since the normal trace on each open interface has a closed graph, $V$ is a Hilbert space equipped with the norm
\[
\|\bm v\|_V^2
=\|\bm v\|_{L^2(\Omega)}^2+\|\nabla\cdot\bm v\|_{L^2(\Omega)}^2
+\|\avg{\bm v\cdot\bm\nu}\|_{L^2(\Gamma)}^2.
\]

To derive the interface identity, take $p_i\in H^1(\Omega_i)$ in each
cell. For $\bm v\in V$, testing \eqref{eq:emi_mixed_ibp} with
$\bm v_i$ and integrating by parts gives
\[
0 = \int_{\Omega_i}\kappa_i^{-1}\bm u_i \cdot \bm v_i - \int_{\Omega_i}p_i \nabla\cdot \bm v_i + \int_{\partial\Omega_i}p_i \bm v_i\cdot \bm\nu_i.
\]
In turn, on the interface between the domains we have
\begin{equation}\label{eq:interface_term}
\int_{\Gamma_{ij}}p_i \bm v_i\cdot \bm\nu_i + p_j \bm v_j\cdot \bm\nu_j =
\int_{\Gamma_{ij}} \frac{1}{2}(p_i + p_j)(\bm v_i\cdot\bm\nu_i + \bm v_j\cdot\bm\nu_j) +
\int_{\Gamma_{ij}} \frac{1}{2}(\bm v_i\cdot\bm\nu_i - \bm v_j\cdot\bm\nu_j)(p_i-p_j).
\end{equation}
For $\bm v\in V$, the two outward normal traces cancel, so \eqref{eq:interface_term} reduces to
\[
\int_{\Gamma_{ij}}p_i \bm v_i\cdot \bm\nu_i + p_j \bm v_j\cdot \bm\nu_j = \int_{\Gamma_{ij}} \avg{\bm v\cdot \bm\nu}_{ij} \jump{p}_{ij}.
\]
Summing over the compartments and using the homogeneous outer boundary condition, we have
\begin{equation}\label{eq:momentum_mixed}
\int_{\Omega}\kappa^{-1}\bm u\cdot \bm v - \int_{\Omega}p\nabla\cdot \bm v + \sum_{i<j} \int_{\Gamma_{ij}} \avg{\bm v\cdot \bm\nu}_{ij} \jump{p}_{ij}=0\quad\forall \bm v\in V.
\end{equation}
To simplify the notation, we write the final sum in \eqref{eq:momentum_mixed} as $\int_{\Gamma} \avg{\bm v\cdot \bm\nu} \jump{p}$.

These identities lead to the three variational formulations below. In each
case, the bulk unknowns are $\bm u\in V$ and $p\in Q$, with
$p|_{\Omega_i}=p_i$.

\subsection[Perturbed Darcy-type formulation I]{Perturbed Darcy-type formulation I}\label{sec:darcysurf} Let us recall that in the primal formulation
of \eqref{eq:emi_primal} the dynamic condition \eqref{eq:emi_robin} naturally arises from the integration by parts of
\eqref{eq:emi_vol}. In particular, on the interface $\Gamma_{ij}$ we have
\begin{equation}\label{eq:momentum_primal}
\int_{\Gamma_{ij}} (-\kappa_i \nabla p_i \cdot \bm\nu_i) \jump{q}_{ij} = \int_{\Gamma_{ij}} \left(\partial_t \jump{p}_{ij} + f_{ij} \right) \jump{q}_{ij}\quad\forall (q_i, q_j)\in H^1(\Omega_i)\times H^1(\Omega_j).
\end{equation}
Approximating the time derivative by
$\partial_t p(t_n)\approx(p^n-p^{n-1})/\delta t$ leads to an update rule for
the current potential $p^n$ in terms of $p^{n-1}$ from the previous time
step.\footnote{We set $t_n=n\delta t$, where $\delta t$ is the time-step
size. Superscripts $n$ and $n-1$ denote the current and previous time levels,
respectively, while the superscript $0$ is reserved for initial data at
$t=0$; in particular, $f^n=f(\cdot,t_n)$.}

Comparing \eqref{eq:momentum_mixed} with \eqref{eq:momentum_primal} we observe that the integration by parts of \eqref{eq:emi_mixed_ibp}
yields $\jump{p}$ rather than its time derivative. However, a time stepping scheme can be obtained if we first discretize
the condition \eqref{eq:emi_robin} in time and then proceed with the variational formulation (note that in the primal formulation
we obtained the variational problem first and discretized in time afterwards).
If we replace the interface condition \eqref{eq:emi_mixed_robin} in
\eqref{eq:emi_mixed_local} by the following approximation
\[
\bm u_i^n\cdot\bm\nu_i = \frac{\jump{p^n}_{ij}-\jump{p^{n-1}}_{ij}}{\delta t} + f_{ij}^n\mbox{ on }\Gamma_{ij},
\]
then $\jump{p^n}_{ij}$ can be substituted from the interface condition into
\eqref{eq:momentum_mixed} at $t_n$, leading to the time-stepping scheme: 
Given $p^{n-1}\in Q$ with a well-defined membrane jump
$\jump{p^{n-1}}\in\varLambda$, find $(\bm u^n,p^n)\in V\times Q$ such that
\begin{equation}\label{eq:darcysurf}
\begin{aligned}
  &\int_{\Omega}\kappa^{-1}\bm u^n\cdot \bm v + \delta t \int_{\Gamma}\avg{\bm u^n\cdot \bm\nu} \avg{\bm v\cdot \bm\nu}
  - \int_{\Omega}p^n\nabla\cdot \bm v \\
  &\qquad= \int_{\Gamma}\avg{\bm v\cdot \bm\nu} (\delta t f^n - \jump{p^{n-1}}),\\
  &-\int_{\Omega}q\operatorname{div} \bm u^n = 0,
\end{aligned}
\end{equation}
for any $(\bm v,q)\in V\times Q$.
The operator in \eqref{eq:darcysurf} extends the perturbed Darcy operator of
Kuchta et al.~\cite[eq.~(5.12)]{kuchta2021emi} to multiple cells.
They recover the membrane potential from the bulk potential jump or the
normal current~\cite[Sec.~5.5.2]{kuchta2021emi}.
Formulation~I uses the jump as the membrane datum for the next step.
For well-posedness results, see \cite{konno2011mixed, lee2022forward}.

To examine how the time-step size affects the accuracy of formulation~I,
we use manufactured solutions on $\Omega=(0,1)^2$ with a single cell
$\Omega_1=(0.25,0.75)^2$. We set $\kappa_0=2$ and $\kappa_1=3$ and define
\begin{equation}\label{eq:mms}
P_0=\sin(\pi(x-y)),\qquad
P_1=\frac{\kappa_0}{\kappa_1}P_0+\sin(2\pi x)\sin(2\pi y).
\end{equation}
Using these spatial profiles, we construct manufactured solutions
$p_i(\cdot,t)=P_i(\cdot)F(t)$ with $F(t)=t$, $F(t)=t^2$, or
$F(t)=\exp t$. All three choices satisfy the flux balance condition.
For the manufactured solution tests in this section, we use
$\nabla\cdot\bm u=g$, with
$g|_{\Omega_i}=-\nabla\cdot(\kappa_i\nabla p_i)$, and prescribe the exact
normal flux on $\partial\Omega$.
The initial flux $\bm u_i=-\kappa_i\nabla p_i$ is nonzero only
for $F(t)=\exp t$. All errors are evaluated at $T=1$.

We discretize \eqref{eq:darcysurf} using lowest-order Raviart--Thomas
elements, $\mathbb{RT}_0$, for the flux. For the potential we use the space
$Q_h\subset Q$ of elementwise constants ($\mathbb{P}_0$).
The boundary flux degrees of freedom are assigned using the exact normal flux. 
On each membrane facet, we compute $\jump{p_h^{n-1}}$ as the oriented
difference between the bulk potential values in the two adjacent elements at
the previous time step, using the sign convention for $\jump{p}_{ij}$.

\begin{figure}
  \centering
  \includegraphics[width=0.9\textwidth]{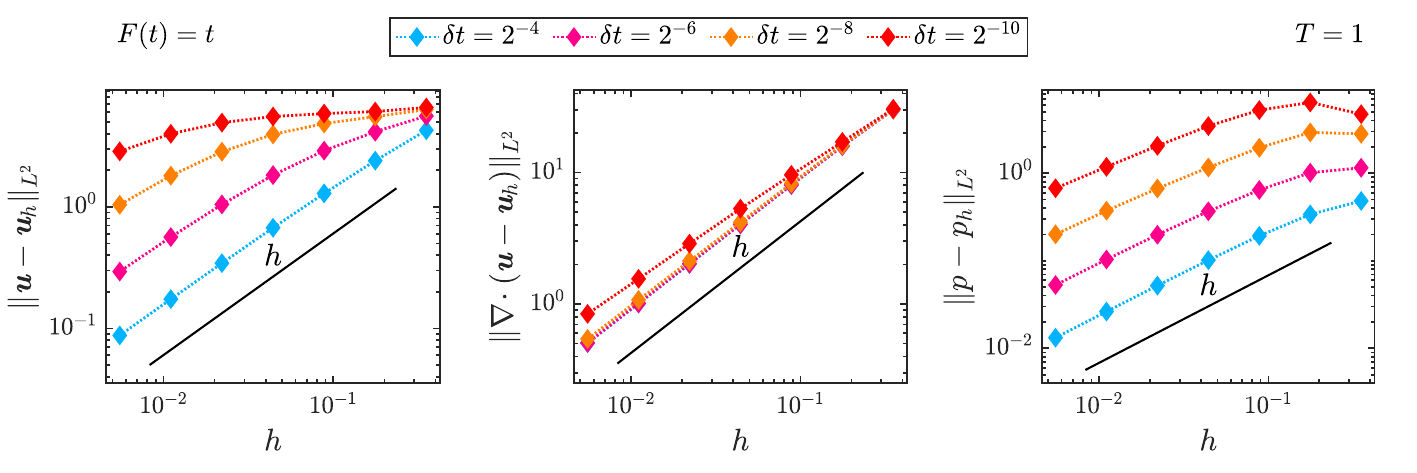}
  \caption{
    Spatial convergence of formulation~I \eqref{eq:darcysurf} using
    $\mathbb{RT}_0\times\mathbb{P}_0$ elements and the manufactured
    solutions $p_i(\cdot,t)=P_i(\cdot)F(t)$ with spatial profiles
    given by \eqref{eq:mms} and $F=t$. The panels show the $L^2(\Omega)$ errors
    in the flux (left), its divergence (middle), and the potential
    (right), evaluated at $T=1$.
  }
  \label{figure:cvrg_darcysurf}
\end{figure}

Figure~\ref{figure:cvrg_darcysurf} compares the errors under mesh
refinement for different time-step sizes and $F(t)=t$; the results for
$F(t)=t^2$ and $F(t)=\exp t$ are qualitatively the same. The divergence and potential
errors exhibit approximately first-order spatial convergence.
At a fixed mesh resolution, however, both the flux and potential
$L^2$ errors increase as the time step is reduced.

\subsection[Perturbed Darcy-type formulation II]{Perturbed Darcy-type formulation II}\label{sec:darcybulk}
To avoid recomputing the bulk potential jump at each time step, we
differentiate the constitutive relation in time. The resulting two-field
scheme uses the previous flux and potential in volume integrals.
Assume that $p_i\in H^1(0,T;H^1(\Omega_i))$ for each $i=0,\cdots,N$. 
Since $\kappa_i$ is independent of time, taking the weak time derivative 
of the flux equation $\bm u_i=-\kappa_i\nabla p_i$ gives the first 
equation of the following system.
\begin{subequations}\label{eq:emi_mixed_local_dt}
  \begin{align}
    \label{eq:emi_mixed_ibp_dt}
    \kappa^{-1}_i\partial_t \bm u_i +\nabla \partial_t p_i &= 0 &\mbox{ in }\Omega_i,\\
    \nabla\cdot \bm u_i &= 0 &\mbox{ in }\Omega_i,\\
    \bm u_i\cdot \bm\nu_i  + \bm u_j \cdot \bm\nu_j &= 0 &\mbox{ on }\Gamma_{ij},\\
    \label{eq:emi_mixed_robin_dt}
    \bm u_i\cdot \bm\nu_i - \partial_t \jump{p}_{ij} - f_{ij} &= 0 &\mbox{ on }\Gamma_{ij},\\
    \bm u_0 \cdot \bm\nu_0 &= 0 &\mbox{ on }\partial\Omega.
  \end{align}
\end{subequations}
Then, testing \eqref{eq:emi_mixed_ibp_dt} with $\bm v\in V$ yields
\[
\int_{\Omega}\kappa^{-1}\bm v\cdot \partial_t \bm u - \int_{\Omega}\partial_t p\nabla\cdot \bm v + \int_{\Gamma} \avg{\bm v\cdot \bm\nu} \partial_t \jump{p}=0\quad\forall \bm v\in V,
\]
and we can readily substitute the interface condition \eqref{eq:emi_mixed_robin_dt} so that $\bm u\in V$ satisfies
\[
\int_{\Omega}\kappa^{-1}\partial_t \bm u\cdot \bm v - \int_{\Omega}\partial_t p\nabla\cdot \bm v + \int_{\Gamma} \avg{\bm v\cdot \bm\nu} (\avg{\bm u\cdot\bm\nu} - f)=0\quad\forall \bm v\in V.
\]
Discretizing
the temporal derivatives yields the
second variational formulation: Given $(\bm u^{n-1},p^{n-1})$, find
$(\bm u^n,p^n)\in V\times Q$ such that
\begin{equation}\label{eq:darcybulk}
\begin{aligned}
  &\int_{\Omega}\kappa^{-1}\bm u^n\cdot \bm v + \delta t \int_{\Gamma}\avg{\bm u^n\cdot \bm\nu} \avg{\bm v\cdot \bm\nu}
  - \int_{\Omega}p^n\nabla\cdot \bm v \\
  &\qquad= \int_{\Omega}(\kappa^{-1}\bm u^{n-1}\cdot \bm v - p^{n-1}\nabla\cdot \bm v) + \int_{\Gamma}\avg{\bm v\cdot \bm\nu} \delta t f^n,\\
  &-\int_{\Omega}q\operatorname{div} \bm u^n = 0\end{aligned}
\end{equation}
for any $(\bm v,q)\in V\times Q$.
Note that the scheme requires an initial flux $\bm u^0$. Moreover, the operators (left-hand sides) induced by
 \eqref{eq:darcybulk} and \eqref{eq:darcysurf} are identical and the schemes differ only in their respective right-hand sides.

To examine the effect of the initial flux on formulation~II
\eqref{eq:darcybulk}, we use the same manufactured solutions and
$\mathbb{RT}_0\times\mathbb{P}_0$ discretization as in
\cref{sec:darcysurf}. We interpolate the initial potential into
$\mathbb{P}_0$ and set $\bm u_h^0=0$. This agrees with the exact
initial flux for $F(t)=t$ and $F(t)=t^2$. For $F(t)=\exp t$,
the exact initial flux is nonzero.

\begin{figure}
  \centering
  \includegraphics[width=0.9\textwidth]{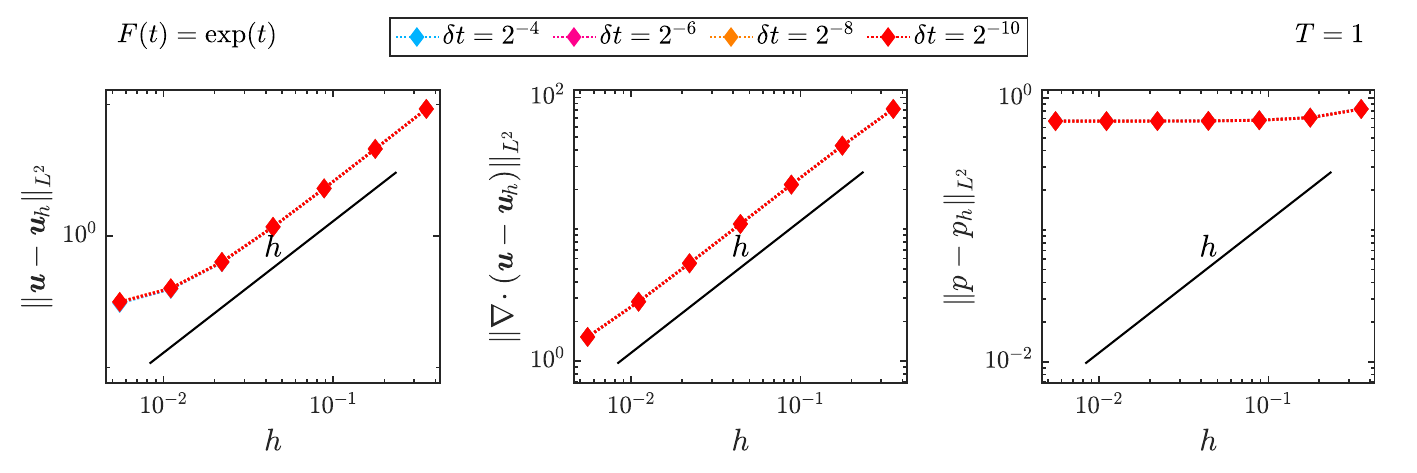}
  \caption{
    Spatial convergence of formulation~II \eqref{eq:darcybulk} for the EMI problem \eqref{eq:emi_primal},
    using the manufactured solutions $p_i=P_i F(t)$ with the spatial profiles in \eqref{eq:mms} and $F=\exp t$.
    Spatial discretization by $\mathbb{RT}_0\times\mathbb{P}_0$ elements.
    Errors at $T=1$ are shown for the flux (left), its divergence
    (middle), and the potential (right), all in $L^2(\Omega)$.
    The initial discrete flux is $\bm u_h^0=0$.
  }
  \label{fig:cvrg_darcybulk}
\end{figure}

For $F(t)=t$ and $F(t)=t^2$, the flux, its divergence, and the potential
converge at approximately first order in $L^2(\Omega)$ (not shown).
For $F(t)=\exp t$, Figure~\ref{fig:cvrg_darcybulk} shows that the divergence
error still converges at first order, whereas the potential error levels off
under mesh refinement and the flux error decreases more slowly on the finer meshes.

Since formulation~II uses the time derivative of the constitutive relation
\eqref{eq:momentum_mixed}, we impose the relation itself at $t=0$ to
obtain a compatible initial flux. We keep $p_h^0$ fixed and take
$\jump{p_h^0}$ as the initial membrane potential. The resulting
weighted flux mass problem is
\[
\int_\Omega\kappa^{-1}\bm u_h^0\cdot\bm v_h
=\int_\Omega p_h^0\nabla\cdot\bm v_h
-\int_\Gamma\jump{p_h^0}\avg{\bm v_h\cdot\bm\nu}
\quad\forall\bm v_h\in V_h.
\]
We seek $\bm u_h^0$ in the Raviart--Thomas space with the prescribed initial
normal flux on $\partial\Omega$. The test functions in $V_h$ have zero normal
trace there.

For $F(t)=\exp t$, using this compatible initial flux removes the
potential-error plateau observed in Figure~\ref{fig:cvrg_darcybulk}
with $\bm u_h^0=0$. Under mesh refinement, both the flux and the bulk
potential then converge at approximately first order in $L^2(\Omega)$.

For the linear PDE considered here, solving the flux mass problem once
at $t=0$ suffices. In the splitting scheme of \cref{sec:preliminaries},
the same mass problem is solved after each ODE step, with the latest bulk
potential and the updated voltage in the membrane integral, oriented as
$\jump{p}_{ij}=p_i-p_j$.

With this initialization, formulation~II gives the same flux and bulk
potential as formulation~III; see \cref{subsec:formulation_relations}
and Figure~\ref{fig:cvrg_lm}.

\subsection{Lagrange multiplier formulation}\label{sec:lm}
The Lagrange multiplier formulation requires only the initial membrane potential.

As in the three-field schemes of Tveito et al.~\cite[Sec.~2.3.3]{tveito2017cell}
and Kuchta et al.~\cite[eq.~(5.14)]{kuchta2021emi}, we represent the potential
jump on each $\Gamma_{ij}$ by an independent membrane variable $\lambda\in\varLambda$.
For the general mixed finite element framework with Lagrange multipliers,
see \cite{babuvska2003mixed, arnold1985mixed}.
 The constitutive equation \eqref{eq:momentum_mixed} then reads
 \[
\int_{\Omega}\kappa^{-1}\bm u\cdot \bm v - \int_{\Omega}p\nabla\cdot \bm v + \sum_{i<j} \int_{\Gamma_{ij}} \avg{\bm v\cdot \bm\nu}_{ij} \lambda=0 \quad\forall \bm v\in V.
\]
We test \eqref{eq:emi_mixed_robin} with $\eta\in\varLambda$ to obtain
\[
\int_{\Gamma}\eta\left(\avg{\bm u\cdot\bm\nu} - \partial_t \jump{p} - f\right)=0
\quad\forall \eta\in\varLambda.
\]

Discretizing the equation in time at this point yields the problem:
Given $\lambda^{n-1}\in\varLambda$, find $(\bm u^n,p^n,\lambda^n)\in V\times Q\times\varLambda$ such that
\begin{equation}\label{eq:lm}
\begin{aligned}
&\int_{\Omega}\kappa^{-1}\bm u^n\cdot \bm v - \int_{\Omega}p^n\nabla\cdot \bm v +\int_{\Gamma}\lambda^n\avg{\bm v\cdot\bm\nu} = 0 &\quad\forall \bm v\in V,\\
&-\int_{\Omega}q\operatorname{div} \bm u^n = 0&\quad\forall{q\in Q},\\
  &\int_{\Gamma}\eta\avg{\bm u^n\cdot \bm\nu} - \int_{\Gamma} {\delta t}^{-1} \lambda^n\eta = \int_{\Gamma}(f^n-{\delta t}^{-1}\lambda^{n-1})\eta&\quad\forall \eta\in \varLambda.\\
\end{aligned}
\end{equation}

\begin{figure}
  \centering
  \includegraphics[width=0.99\textwidth]{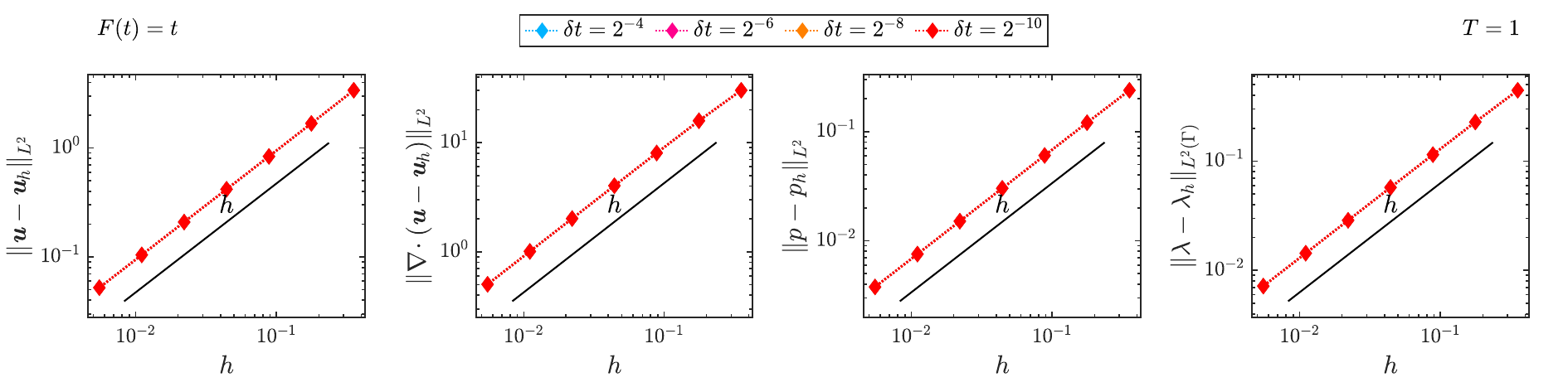}
  \includegraphics[width=0.99\textwidth]{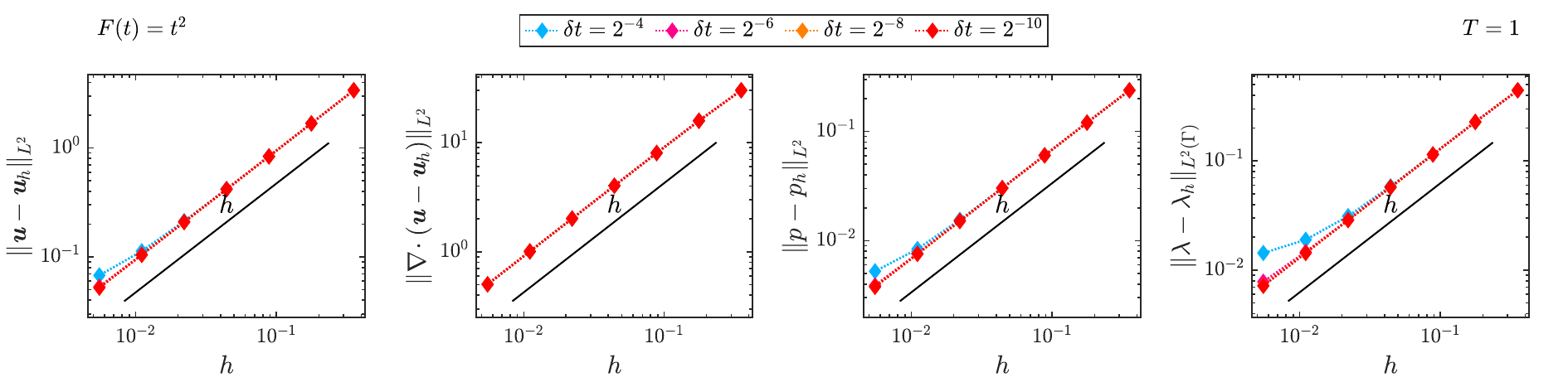}
  \includegraphics[width=0.99\textwidth]{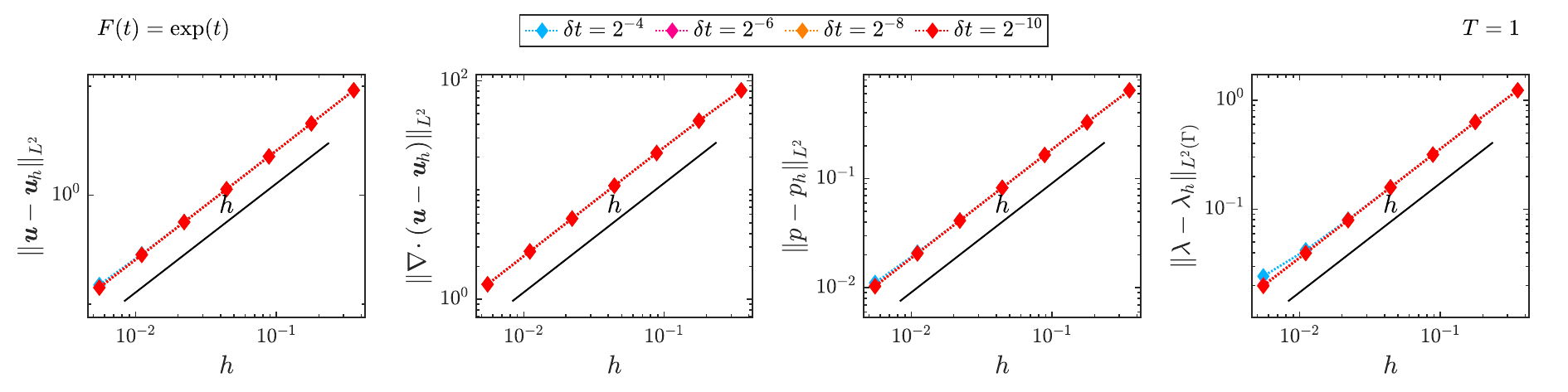}
  \caption{
    Spatial convergence of formulation~III \eqref{eq:lm} for the EMI problem \eqref{eq:emi_primal},
    using the manufactured solutions $p_i=P_i F(t)$ with the spatial profiles in \eqref{eq:mms}. (Top) $F=t$,
    (middle) $F=t^2$ and (bottom) $F=\exp t$. Spatial discretization by $\mathbb{RT}_0\times\mathbb{P}_0\times\mathbb{P}_0$ elements.
    From left to right, the panels show the $L^2(\Omega)$ errors
    in the flux, its divergence, and the potential, followed by the
    $L^2(\Gamma)$ error in the membrane potential, all at $T=1$.
  }
  \label{fig:cvrg_lm}
\end{figure}

To assess spatial convergence for formulation~III \eqref{eq:lm},
we use the manufactured solutions from \cref{sec:darcysurf} and the
$\mathbb{RT}_0\times\mathbb{P}_0\times\mathbb{P}_0$ discretization.
Figure~\ref{fig:cvrg_lm} shows the expected first-order spatial convergence
for the flux, its divergence, and the bulk and membrane potentials
for all three temporal profiles.

\subsection[Relations among the three formulations]{Relations among the three formulations}\label{subsec:formulation_relations}
We compare the fully discrete schemes by tracking the membrane value passed
from one time step to the next and the residual of the discrete constitutive relation.
Consider the $\mathbb{RT}_0\times\mathbb{P}_0$ discretization on a mesh fitted
to the membranes, and let $\varLambda_h$ be the space of functions that
are constant on each membrane facet. Denote by $\Pi_\Gamma$ the
$L^2(\Gamma)$ projection onto $\varLambda_h$. Since the normal trace of
an $\mathbb{RT}_0$ flux is constant on each facet, the third equation
of the discrete formulation \eqref{eq:lm} gives
\[
\lambda_h^n=\lambda_h^{n-1}
+\delta t\bigl(\avg{\bm u_h^n\cdot\bm\nu}-\Pi_\Gamma f^n\bigr).
\]
Substituting this identity into the first equation yields
\[
\begin{aligned}
&\int_\Omega\kappa^{-1}\bm u_h^n\cdot\bm v_h
+\delta t\int_\Gamma
  \avg{\bm u_h^n\cdot\bm\nu}\avg{\bm v_h\cdot\bm\nu}
-\int_\Omega p_h^n\nabla\cdot\bm v_h\\
&\qquad=\int_\Gamma
  (\delta t f^n-\lambda_h^{n-1})\avg{\bm v_h\cdot\bm\nu}
  \qquad\forall\bm v_h\in V_h,
\end{aligned}
\]
while the discrete divergence equation is unchanged. Since $\avg{\bm v_h\cdot\bm\nu}\in\varLambda_h$, the projection may be omitted from the right-hand side. 
After eliminating the current membrane potential, formulations~I and~III have the same left-hand-side operator.
Their right-hand sides differ only in the value used for the previous membrane potential.
Formulation~I uses the jump $\jump{p_h^{n-1}}$ of the bulk potential.
Formulation~III uses the separately stored membrane potential $\lambda_h^{n-1}$, which can differ from that jump.
Formulation~III can therefore be implemented as a two-field solve followed by the update of $\lambda_h^n$;
for each of the three temporal profiles, this implementation reproduced formulation~III to within numerical solution accuracy.

For formulation~II, take the same initial membrane potential $\lambda_h^0$ as
in formulation~III and reconstruct $\lambda_h^n$ from the computed fluxes
using the membrane recurrence above. For $\bm v_h\in V_h$, define the
discrete constitutive residual by
\[
r_h^n(\bm v_h)=
\int_\Omega\kappa^{-1}\bm u_h^n\cdot\bm v_h
-\int_\Omega p_h^n\nabla\cdot\bm v_h
+\int_\Gamma\lambda_h^n\avg{\bm v_h\cdot\bm\nu}.
\]
The first equation of \eqref{eq:darcybulk}, together with the membrane recurrence and the projection identity above, yields
\[
r_h^n(\bm v_h)-r_h^{n-1}(\bm v_h)=0\quad\forall\bm v_h\in V_h.
\]
Thus $r_h^n=r_h^0$ for every $n$. With $\lambda_h^0=\jump{p_h^0}$, the
initialization in \cref{sec:darcybulk} gives $r_h^0=0$. More generally,
whenever $r_h^0=0$ and the data and discrete constraints agree, the solution
of formulation~II together with the reconstructed membrane potential satisfies
formulation~III at every subsequent time step. The reconstruction is needed
only for this equivalence argument. For $F(t)=\exp t$, the fluxes and potentials
from the two formulations agreed to solver accuracy with compatible initialization.
In the following section, we retain the membrane multiplier in the
interface system to show how BDDC averaging preserves both current
balance and the membrane constraint.

\section{Scalable solvers}\label{sec:solvers}
In this section, we construct and analyze a BDDC preconditioner for the coupled three-field system arising from \eqref{eq:lm}.

At a fixed time step, we omit the superscript $n$ from the current
unknowns. The discrete form of \eqref{eq:lm} is
\begin{equation}\label{eq:matrixform}
  \begin{bmatrix}
    A&B^T&M^T\\
    B&0&0\\
    M&0&-N_\lambda
  \end{bmatrix}
  \begin{bmatrix}
    \bm u\\ p\\ \lambda
  \end{bmatrix}
=
\begin{bmatrix}
    0\\ 0\\  f_\varLambda
  \end{bmatrix}.
\end{equation}
Here $A$ is the flux mass matrix for $\int_\Omega\kappa^{-1}\bm u\cdot\bm v$, and $N_\lambda$ is the membrane mass matrix for $\delta t^{-1}\int_\Gamma\lambda\eta$.
The block $B$ represents the discrete negative divergence.
Eliminating $\lambda$ gives the two-field flux block $A_{\delta t}=A+M^TN_\lambda^{-1}M$. The vector $f_\varLambda$ collects
the right-hand side of the third equation in \eqref{eq:lm}, i.e., its entries
are $\int_\Gamma(f^n-\delta t^{-1}\lambda^{n-1})\eta_k$, where $\{\eta_k\}$ is the
basis of the discrete multiplier space.

We choose a lifting that satisfies the bulk and membrane constraints in
\eqref{eq:matrixform}. The resulting correction satisfies their homogeneous
forms and can therefore be initialized at zero. For the homogeneous bulk and boundary data
in \eqref{eq:matrixform}, it suffices to lift the membrane load, and we take
$(\bm u_\ell,p_\ell,\lambda_\ell)=(0,0,-N_\lambda^{-1}f_\varLambda)$.
The correction
$(\bm u_r,p_r,\lambda_r)
=(\bm u,p,\lambda)-(\bm u_\ell,p_\ell,\lambda_\ell)$
then satisfies the system \eqref{eq:matrixform} with the same matrix and
the right-hand side
\begin{equation}\label{eq:matrixform_correction}
(\bm g,0,0)^T,\qquad \bm g=M^TN_\lambda^{-1}f_\varLambda,
\end{equation}
for the homogeneous bulk and boundary data in \eqref{eq:matrixform}.

For a volume source $g$ and a compatible prescribed outer normal flux,
we choose $\bm u_\ell$ with that normal flux such that
$(q_h,\nabla\cdot\bm u_\ell)_\Omega=(q_h,g)_\Omega$ for all $q_h\in Q_h$.
Setting $p_\ell=0$ and
$\lambda_\ell=N_\lambda^{-1}(M\bm u_\ell-f_\varLambda)$
again gives homogeneous constraints for the correction.
In the BDDC construction below, we omit the subscript $r$ from the
correction variables.

\subsection{Space decompositions}\label{subsec:space_decompositions}
To facilitate the construction of the BDDC preconditioner, we refine the physical partition described in \cref{sec:preliminaries}. Each intracellular cell continues to constitute a single subdomain, while the extracellular compartment is divided into $N_e$ connected, non-overlapping subdomains. Setting $N_s:=N+N_e$, we number the computational subdomains $D_0,\cdots,D_{N_s-1}$ according to
\[
\overline{\Omega}_0=\bigcup_{i=0}^{N_e-1}\overline{D}_i,
\qquad D_{N_e+j-1}=\Omega_j,\quad j=1,\cdots,N.
\]
 Thus, $N$ denotes the number of cells and $N_s$ the total number of BDDC subdomains.

Let $\Gamma_D$ denote the union of interfaces between computational subdomains, with its membrane and artificial parts distinguished as:
\[
\Gamma_D:=\bigcup_{i<j}(\partial D_i\cap\partial D_j),
\qquad \Gamma_{\mathrm m}:=\Gamma,
\qquad \Gamma_{\mathrm a}:=\Gamma_D\setminus\Gamma_{\mathrm m}.
\]
Here $\Gamma_{\mathrm m}$ is the physical membrane skeleton, while
$\Gamma_{\mathrm a}$ consists of interfaces introduced inside $\Omega_0$
and carries no membrane multiplier. For each $D_i$, set
\[
\Gamma_i:=\partial D_i\cap\Gamma_D,\qquad
\Gamma_{\mathrm m,i}:=\partial D_i\cap\Gamma_{\mathrm m},\qquad
\Gamma_{\mathrm a,i}:=\partial D_i\cap\Gamma_{\mathrm a}.
\]
Let $\bm\nu^{(i)}$ denote the outward unit normal to $D_i$, and set $\kappa^{(i)}:=\kappa|_{D_i}$.

For the purposes of the analysis, we assume a conforming, shape-regular coarse partition in which each $D_i$ is a union of a uniformly bounded number of coarse elements with diameters comparable to $\operatorname{diam}(D_i)$. Adjacent subdomains have comparable diameters, and every interface face has a diameter comparable to those of its neighboring subdomains. The number of faces per subdomain is uniformly bounded. The fine mesh conforms to the partition and is quasi-uniform on each $D_i$. For coarse rectangles or hexahedra, these assumptions give the mixed Darcy averaging estimate of \cite[Lemma~5.6]{Tu2005}. For more general partitions, we assume the same estimate with a constant depending only on the mesh and subdomain regularity.

\begin{remark}[Subdivision of elongated cells]
An elongated cell may also be subdivided into shorter subdomains whose faces
cover its membrane. On the new interior faces, the mean normal flux is taken
as a primal variable, as on artificial faces, while the membrane multiplier
remains confined to the physical membrane; the geometric assumptions above
then carry over.
\end{remark}

To construct the preconditioner, let $\bm V^{(i)}$ denote the local finite
element flux space on $D_i$. We decompose this space into its interior and
interface subspaces, denoted by the subscripts $I$ and $\Gamma$, respectively,
so that $\bm V^{(i)} = \bm V_I^{(i)} \oplus \bm V_\Gamma^{(i)}$. The corresponding
product spaces are
\[
\bm V_I := \prod_{i=0}^{N_s-1} \bm V_I^{(i)},
\qquad \bm V_\Gamma := \prod_{i=0}^{N_s-1} \bm V_\Gamma^{(i)},
\qquad \bm V_\Delta:=\prod_{i=0}^{N_s-1}\bm V_\Delta^{(i)},
\]
where $\bm V_\Delta^{(i)}$ is the local dual space introduced below.
Functions in $\bm V_\Gamma$ generally have discontinuous normal traces across
$\Gamma_D$. We therefore define $\widehat{\bm V}_\Gamma$ as the subspace of
$\bm V_\Gamma$ with continuous oriented normal fluxes across the interface.

To define the preconditioner, we partition the interface degrees of freedom into
primal and dual variables, denoted by the subscripts $\Pi$ and $\Delta$,
respectively. Let $\bm V_\Pi^{(i)}$ and $\bm V_\Delta^{(i)}$ be the corresponding
local spaces, and let $\widehat{\bm V}_\Pi$ denote the fully assembled global coarse space.
The partially assembled interface space is then
$\widetilde{\bm V}_\Gamma=\bm V_\Delta\oplus\widehat{\bm V}_\Pi$.
Here, the primal variables are continuous across the interface, whereas
$\bm V_\Delta^{(i)}$ consists of local interface functions that vanish at the
primal degrees of freedom. Let $\mathcal F_i$ be the collection of
connected subdomain faces in $\Gamma_i$, each lying entirely in either
$\Gamma_{\mathrm m,i}$ or $\Gamma_{\mathrm a,i}$.
Following \cite{Oh2018,zampini2017multilevel}, we choose the average normal flux
on every $F\in\mathcal F_i$, including artificial faces, as a primal
degree of freedom.
More precisely, we assume that the dual space satisfies the no-net-flux condition
\begin{equation}\label{eq:fluxprimal}
  \int_{F} \bm v_\Delta^{(i)} \cdot \bm\nu^{(i)} = 0
  \quad \forall F\in\mathcal F_i,\quad
  \forall \bm v_\Delta^{(i)}\in \bm V_\Delta^{(i)}.
\end{equation}

Let $p_{\mathrm c}$ and $Q_{\mathrm c}$ denote the coarse potential and its associated space, respectively. The discrete potential space is then decomposed as
\[
Q_h=Q_I\oplus Q_{\mathrm c},
\qquad
Q_I=\prod_{i=0}^{N_s-1} Q_I^{(i)},
\qquad
Q_I^{(i)}:=\left\{q_h\in Q_h|_{D_i}:\int_{D_i}q_h\,dx=0\right\}.
\]
The local coarse potential space $Q_{\mathrm c}^{(i)}$ is the
$L^2(D_i)$-orthogonal complement of $Q_I^{(i)}$ in $Q_h|_{D_i}$.
It is spanned by the constant function on $D_i$, so the coarse
component of $q_h$ is its subdomain mean
$|D_i|^{-1}\int_{D_i}q_h\,dx$. 
The global coarse potential space is then defined as
\[
Q_{\mathrm c}:=\biggl\{q_{\mathrm c}:q_{\mathrm c}|_{D_i}
=q_{\mathrm c}^{(i)}\in\mathbb R,
\quad \sum_{i=0}^{N_s-1} q_{\mathrm c}^{(i)}|D_i|=0\biggr\}.
\]

Finally, let $\widehat\varLambda$ denote the fully assembled discrete
multiplier space on $\Gamma_{\mathrm m}$, and let $\varLambda^{(i)}$ be its
local counterpart on $\Gamma_{\mathrm m,i}$. On a membrane face
$F\subset\partial D_i\cap\partial D_j$ with $i<j$, we use the signed local
copies $\lambda^{(i)}=\lambda|_F$ and $\lambda^{(j)}=-\lambda|_F$,
and the same convention for test functions. The sum of the two local
coupling terms then gives the oriented average flux in \eqref{eq:lm}.
The broken multiplier space is
$\widetilde\varLambda=\prod_{i=0}^{N_s-1}\varLambda^{(i)}$.
If $\Gamma_{\mathrm m,i}=\varnothing$, the local multiplier space is empty and the corresponding multiplier blocks are omitted.

Using these space decompositions, the correction system \eqref{eq:matrixform}, \eqref{eq:matrixform_correction} can be written as
\begin{equation}\label{eq:split}
  \begin{bmatrix}
A_{II} & B_{II}^T & A_{I\Gamma} & 0 & 0\\
B_{II} & 0 & B_{I\Gamma} & 0 &0 \\
A_{I\Gamma}^T & B_{I\Gamma}^T & A_{\Gamma\Gamma} & B_{\mathrm c\Gamma}^T & M_{\Gamma\Gamma}^T\\
0 & 0 & B_{\mathrm c\Gamma} & 0& 0\\
0 & 0 & M_{\Gamma\Gamma} &0 &-N_{\lambda,\Gamma\Gamma}
\end{bmatrix}
\begin{bmatrix}
\bm u_I\\
p_I \\
\bm u_\Gamma \\
p_{\mathrm c}\\
\lambda
\end{bmatrix}
=
\begin{bmatrix}
\bm g_I\\0\\ \bm g_\Gamma \\ 0 \\0
\end{bmatrix}.
\end{equation}
Here, the matrix blocks are the restrictions of $A$, $B$, $M$, and $N_\lambda$ to
the spaces introduced above, while $\bm g_I$ and $\bm g_\Gamma$ are the
corresponding components of the right-hand side. In particular,
$B_{\mathrm c\Gamma}$ couples the subdomain potential averages to the interface fluxes.
We have also used
$\int_{D_i}(\operatorname{div}\bm v_I^{(i)})p_{\mathrm c}^{(i)}\,dx=0$ 
for $\bm v_I^{(i)}\in\bm V_I^{(i)}$ and $p_{\mathrm c}^{(i)}\in Q_{\mathrm c}^{(i)}$.

\subsection{Scaling operators}
We now introduce the Boolean restriction operators
\[
\begin{array}{llll}
R_\Gamma^{(i)}:\widehat{\bm V}_\Gamma\to\bm V_\Gamma^{(i)},
&R_\Delta^{(i)}:\bm V_\Delta\to\bm V_\Delta^{(i)},
&R_\Pi^{(i)}:\widehat{\bm V}_\Pi\to\bm V_\Pi^{(i)},
&\overline R_\Gamma^{(i)}:\widetilde{\bm V}_\Gamma\to\bm V_\Gamma^{(i)}.
\end{array}
\]
Their direct sums define the canonical injections
$R_\Gamma:\widehat{\bm V}_\Gamma\to\bm V_\Gamma$,
$\overline R_\Gamma:\widetilde{\bm V}_\Gamma\to\bm V_\Gamma$, and
$\widetilde R_\Gamma:\widehat{\bm V}_\Gamma\to\widetilde{\bm V}_\Gamma$.
Here, $\widetilde R_\Gamma$ preserves the assembled primal variables and
replicates the dual variables in the adjacent subdomains.

We use coefficient-dependent weights of the type employed in
Neumann--Neumann methods. For an interface degree of freedom $x$ belonging to
$\Gamma_i$, define
\[
\delta_i^\dagger(x):=
\frac{(\kappa^{(i)})^{-1}}{\sum_{j\in\mathcal N_x}(\kappa^{(j)})^{-1}},
\]
where $\mathcal N_x$ is the index set of computational subdomains sharing
$x$.  The scaled local
restrictions $R_{D,\Gamma}^{(i)}$ and $R_{D,\Delta}^{(i)}$ are obtained by
multiplying the unique nonzero entry in the corresponding row of
$R_\Gamma^{(i)}$ and $R_\Delta^{(i)}$, respectively, by
$\delta_i^\dagger(x)$. Combining the identity on the primal variables with
the scaled dual restrictions gives
$\widetilde R_{D,\Gamma}:\widehat{\bm V}_\Gamma\to\widetilde{\bm V}_\Gamma$.

For the multiplier space, we analogously define the canonical injection
$\widetilde R_{\lambda,\Gamma}:\widehat\varLambda\to\widetilde\varLambda$
and its scaled counterpart
$\widetilde R_{D,\lambda,\Gamma}:\widehat\varLambda
\to\widetilde\varLambda$. The multiplier operators act only on
$\Gamma_{\mathrm m}$, using the same orientations and weights as the
corresponding flux operators there.
Since the weights form a partition of unity, we have
$\widetilde R_{D,\Gamma}^T\widetilde R_\Gamma=I$ and
$\widetilde R_{D,\lambda,\Gamma}^T\widetilde R_{\lambda,\Gamma}=I$.

\subsection{Local problems}
Local assembly is performed independently on each subdomain, yielding
\begin{equation}\label{eq:localproblem0}
\begin{bmatrix}
A^{(i)} & \left(B^{(i)}\right)^T & \left(M^{(i)}\right)^T \\
B^{(i)} & 0 & 0\\
M^{(i)} & 0 & -N_\lambda^{(i)}
\end{bmatrix}.
\end{equation}
Only membrane trace degrees of freedom couple to $\lambda$; the columns of $M^{(i)}$ associated with artificial interfaces are zero.
The blocks $A^{(i)}$, $B^{(i)}$, $M^{(i)}$, and $N_\lambda^{(i)}$ are the matrices of the
local bilinear forms
\[\begin{aligned}
a_i(\bm w,\bm v)&:=\int_{D_i}(\kappa^{(i)})^{-1}\bm w\cdot\bm v,
& b_i(\bm v,q)&:=-\int_{D_i}q\,\nabla\cdot\bm v,\\
m_i(\bm v,\eta)&:=\frac12\int_{\Gamma_{\mathrm m,i}}
\eta\,\bm v\cdot\bm\nu^{(i)},
& n_i(\lambda,\eta)&:=\frac12\delta t^{-1}
\int_{\Gamma_{\mathrm m,i}}\lambda\eta,
\end{aligned}\]
for $\bm v,\bm w\in\bm V^{(i)}$, $q\in Q_h|_{D_i}$, and $\eta,\lambda\in\varLambda^{(i)}$.

\subsection{Schur complement reduction}
We now eliminate the subdomain-interior fluxes and zero-mean potentials to obtain a reduced interface problem. The following standard discrete inf-sup condition ensures 
the solvability of the interior problems.
\begin{lemma}\label{lem:lbb}
For every $q_i\in Q_I^{(i)}$, we have the inequality
\begin{equation}\label{ineq:lbb}
  \sup_{\bm v_i\in\bm V_I^{(i)}\setminus\{\bm0\}}
  \frac{b_i(\bm v_i,q_i)}
  {\|\bm v_i\|_{H(\operatorname{div};D_i)}}
  \geq \beta_{D_i}\|q_i\|_{0,D_i},
\end{equation}
where $\beta_{D_i}>0$ is a discrete inf-sup constant for the divergence
bilinear form $b_i$ on $\bm V_I^{(i)}\times Q_I^{(i)}$. For this local
$\mathbb{RT}_0\times\mathbb{P}_0$ pair, $\beta_{D_i}$ can be chosen
independently of the fine-mesh size $h$ \cite{brezzi1991}.
\end{lemma}

For a prescribed interface flux $\bm v_\Gamma^{(i)}\in\bm V_\Gamma^{(i)}$, solving for the interior flux and potential defines the local flux Schur complement
$S_\Gamma^{(i)}$ through
\begin{equation}\label{eq:SGamma}
\begin{bmatrix}
 A_{II}^{(i)} & (B_{II}^{(i)})^T & A_{I\Gamma}^{(i)} \\
 B_{II}^{(i)} & 0 & B_{I\Gamma}^{(i)} \\
 (A_{I\Gamma}^{(i)})^T
 & (B_{I\Gamma}^{(i)})^T & A_{\Gamma\Gamma}^{(i)}\\
\end{bmatrix}
\begin{bmatrix}
\bm v_I^{(i)} \\
p_I^{(i)} \\
\bm v_\Gamma^{(i)}
\end{bmatrix}
=
\begin{bmatrix}
0 \\
0 \\
S_\Gamma^{(i)} \bm{v}_\Gamma^{(i)}
\end{bmatrix}.
\end{equation}

Assuming that $\kappa$ is uniformly bounded above and below on each $D_i$, and since \cref{lem:lbb} guarantees that $B_{II}^{(i)}$ has full row rank while $A^{(i)}$ is symmetric positive definite, the interior saddle-point matrix in \eqref{eq:SGamma} is nonsingular.
Furthermore, Haynsworth's inertia additivity formula~\cite{haynsworth1968inertia}
implies that $S_\Gamma^{(i)}$ is symmetric positive definite.

We now return to the full three-field system. Ordering the variables of
\eqref{eq:localproblem0} as $(\bm u_I^{(i)},p_I^{(i)},\bm u_\Gamma^{(i)},p_{\mathrm c}^{(i)},\lambda^{(i)})$,
the local matrix takes the block form of \eqref{eq:split} restricted to $D_i$.
Eliminating the interior variables leaves the interface fluxes, the subdomain potential average, and the membrane multipliers coupled
through the local saddle-point matrix
\begin{equation}\label{eq:Schurlocal}
\begin{bmatrix}
S_{\Gamma}^{(i)} & (B_{\mathrm c\Gamma}^{(i)})^T
& (M_{\Gamma\Gamma}^{(i)})^T\\
B_{\mathrm c\Gamma}^{(i)} & 0 & 0\\
M_{\Gamma\Gamma}^{(i)} & 0 & -N_{\lambda,\Gamma\Gamma}^{(i)}
\end{bmatrix}.
\end{equation}
Assembling these reduced local matrices yields the global three-field interface Schur complement
\begin{equation}\label{eq:Schur}
  \widehat{S} := \begin{bmatrix}
\widehat{S}_\Gamma & \widehat B_{\mathrm c\Gamma}^T
& \widehat M_{\Gamma\Gamma}^T\\
\widehat B_{\mathrm c\Gamma} & 0 & 0 \\
\widehat M_{\Gamma\Gamma}&0 & -\widehat N_{\lambda,\Gamma\Gamma}
\end{bmatrix},
\end{equation}
where $\widehat S_\Gamma=R_\Gamma^T S_\Gamma R_\Gamma$, and $S_\Gamma$
is the direct sum of the local Schur complements $S_\Gamma^{(i)}$.
In what follows, we will construct a BDDC preconditioner for this reduced interface system.

\subsection{BDDC preconditioner}
We first define the partially assembled interface flux Schur complement by
\[
\widetilde S_\Gamma
=\overline R_\Gamma^T S_\Gamma\overline R_\Gamma.
\]
The corresponding three-field operator is
\[\widetilde{S} = \begin{bmatrix}
\widetilde{S}_\Gamma & \widetilde{B}_{\mathrm c\Gamma}^T & \widetilde M_{\Gamma\Gamma}^T \\
\widetilde{B}_{\mathrm c\Gamma} & 0 & 0\\
\widetilde M_{\Gamma\Gamma}&0&-\widetilde N_{\lambda,\Gamma\Gamma}
\end{bmatrix},\]
where $\widetilde B_{\mathrm c\Gamma}$ is assembled from the local operators
$B_{\mathrm c\Gamma}^{(i)}$ on $\widetilde{\bm V}_\Gamma$. The operators
$\widetilde M_{\Gamma\Gamma}$ and $\widetilde N_{\lambda,\Gamma\Gamma}$ are assembled
analogously from $M_{\Gamma\Gamma}^{(i)}$ and
$N_{\lambda,\Gamma\Gamma}^{(i)}$, respectively.

The fully and partially assembled operators are related by
\[
\widehat S=\mathcal R^T\widetilde S\mathcal R,
\qquad
\mathcal R:=
\begin{bmatrix}
\widetilde R_\Gamma&0&0\\
0&I&0\\
0&0&\widetilde R_{\lambda,\Gamma}
\end{bmatrix}.
\]
This identity defines the fully assembled blocks
$\widehat B_{\mathrm c\Gamma}$, $\widehat M_{\Gamma\Gamma}$, and
$\widehat N_{\lambda,\Gamma\Gamma}$ in \eqref{eq:Schur}.

The BDDC preconditioner for $\widehat S$ in \eqref{eq:Schur} is given by
\[P_{\mathrm{BDDC}}^{-1}
:= \widetilde{R}_D^T \widetilde{S}^{-1} \widetilde{R}_D,
\quad \widetilde{R}_D = \begin{bmatrix}
\widetilde{R}_{D,\Gamma} & 0 &0\\
0 & I &0\\
0&0& \widetilde R_{D,\lambda,\Gamma}
\end{bmatrix}.\]
In constructing the preconditioner, we require the action of $\widetilde S^{-1}$ on certain vectors; for this purpose,
the block elimination technique presented in \cite{li2006feti} is useful. With the interior variables already eliminated, we collect the remaining unknowns into
\[
\bm x_r=(\bm u_\Delta,\lambda)
\quad\text{and}\quad
\bm x_{\mathrm c}=(\bm u_\Pi,p_{\mathrm c}).
\]
With this ordering, we write
\[
\widetilde S=
\begin{bmatrix}
K_{rr} & K_{r\mathrm c}\\
K_{r\mathrm c}^{T} & K_{\mathrm{cc}}
\end{bmatrix},
\qquad
K_{\mathrm c}:=K_{\mathrm{cc}}
-K_{r\mathrm c}^{T}K_{rr}^{-1}K_{r\mathrm c}.
\]
For a right-hand side $(\bm z_r,\bm z_{\mathrm c})$, the action of the inverse is given by
$\bm x_{\mathrm c}=K_{\mathrm c}^{-1}\bigl(\bm z_{\mathrm c}-K_{r\mathrm c}^{T}K_{rr}^{-1}\bm z_r\bigr)$ and
$\bm x_r=K_{rr}^{-1}\bigl(\bm z_r-K_{r\mathrm c}\bm x_{\mathrm c}\bigr)$.
The block $K_{rr}$ is block diagonal with respect to the subdomains, so its inverse requires independent local solves for the dual fluxes and membrane variables, 
with the primal flux values set to zero. Solving the \(K_{\mathrm c}\) system amounts to a coarse saddle-point problem involving the assembled primal fluxes and the 
subdomain mean potentials in $Q_{\mathrm c}$, since the zero-mean normalization is already incorporated into this space. Local back-substitution then recovers $\bm x_r$.

\subsection{Benign subspaces}
The matrix $\widehat S$ in \eqref{eq:Schur} is symmetric indefinite on the space
$\widehat{\bm V}_\Gamma\times Q_{\mathrm c}\times\widehat\varLambda$. We therefore
introduce the following two benign subspaces:
\[\widehat{\bm V}_{\Gamma,B}=\{(\bm v_\Gamma,\lambda)\in\widehat{\bm V}_\Gamma\times\widehat{\varLambda}:\widehat B_{\mathrm c\Gamma}\bm v_\Gamma=0, \widehat M_{\Gamma\Gamma}\bm v_\Gamma
-\widehat N_{\lambda,\Gamma\Gamma}\lambda=0\},\]
and
\[\widetilde{\bm V}_{\Gamma,B}=\{(\bm v_\Gamma,\lambda)\in\widetilde{\bm V}_\Gamma\times\widetilde{\varLambda}:
\widetilde B_{\mathrm c\Gamma}\bm v_\Gamma=0, \widetilde M_{\Gamma\Gamma}\bm v_\Gamma
-\widetilde N_{\lambda,\Gamma\Gamma}\lambda=0\}.\]
Despite the notation, these are spaces of flux--multiplier pairs rather than
subspaces of the flux space alone. The first constraint imposes zero total
normal flux through each computational subdomain boundary, including both
membrane and artificial faces. The second constraint acts only on
$\Gamma_{\mathrm m}$.

Throughout the following analysis, we assume the local membrane-trace compatibility condition
\begin{equation}\label{eq:trace_compatibility}
\left\{\left.(\bm v_\Gamma^{(i)}\cdot\bm\nu^{(i)})\right|_{\Gamma_{\mathrm m,i}}:
\bm v_\Gamma^{(i)}\in\bm V_\Gamma^{(i)}\right\}
\subset\varLambda^{(i)},\quad i=0,\cdots,N_s-1.
\end{equation}
For the $\mathbb{RT}_0$ discretization used here, the normal flux is
constant on each fine-mesh facet. The $\mathbb P_0$ membrane variable is
defined on the same facets of $\Gamma_{\mathrm m,i}$, so this local
condition holds. No multiplier correspondence is imposed on
$\Gamma_{\mathrm a,i}$. Primal flux degrees of freedom are shared across
subdomains on both interface types, whereas the membrane multiplier
copies in $\widetilde\varLambda$ remain independent.

For any $(\bm v_\Gamma,\lambda)\in\widehat{\bm V}_{\Gamma,B}$ and
$q\in Q_{\mathrm c}$, the definition of the benign subspace and \eqref{eq:Schur} give, with $\bm x=(\bm v_\Gamma,q,\lambda)$,
\[
\bm x^T\widehat S\bm x
  =\bm v_\Gamma^T \widehat S_\Gamma \bm v_\Gamma
  +\lambda^T\widehat N_{\lambda,\Gamma\Gamma}\lambda\geq0.
\]
To distinguish the semidefinite energy from the underlying matrix,
define
\[
\widehat X_B:=\{(\bm v_\Gamma,q,\lambda):
(\bm v_\Gamma,\lambda)\in\widehat{\bm V}_{\Gamma,B},\ q\in Q_{\mathrm c}\},
\qquad
\widehat Y:=\{(0,q,0):q\in Q_{\mathrm c}\}.
\]
The restricted energy vanishes precisely on $\widehat Y$. Following
\cite{LO2006}, we therefore work on the quotient
$\widehat X_B/\widehat Y$, with inner product and norm
\begin{equation}\label{eq:benign_quotient}
\langle[\bm x],[\bm y]\rangle_{\widehat S}
:=\bm x^T\widehat S\bm y,
\qquad
\|[\bm x]\|_{\widehat S}^2:=\bm x^T\widehat S\bm x.
\end{equation}
Here $[\bm x]$ identifies vectors that differ only in their coarse
potential component. This quotient removes the energy degeneracy, not a
nullspace of the full matrix $\widehat S$. The partially assembled spaces
$\widetilde X_B$ and $\widetilde Y$ are defined analogously.

For the local stability analysis, on subdomains with
$\Gamma_{\mathrm m,i}\ne\varnothing$, the second benign constraint determines
$\lambda^{(i)}=(N_{\lambda,\Gamma\Gamma}^{(i)})^{-1}
M_{\Gamma\Gamma}^{(i)}\bm v_\Gamma^{(i)}$. Eliminating this multiplier defines
the local benign operator
\[
S_{B,\Gamma}^{(i)}
:=S_\Gamma^{(i)}
+(M_{\Gamma\Gamma}^{(i)})^T
(N_{\lambda,\Gamma\Gamma}^{(i)})^{-1}
M_{\Gamma\Gamma}^{(i)}.
\]
If $\Gamma_{\mathrm m,i}=\varnothing$, we set
$S_{B,\Gamma}^{(i)}:=S_\Gamma^{(i)}$.
Under \eqref{eq:trace_compatibility}, the membrane constraint gives
$\lambda^{(i)}=\delta t\,\bm v_\Gamma^{(i)}\cdot\bm\nu^{(i)}$
on $\Gamma_{\mathrm m,i}$,
so the local energy on each subdomain $D_i$ is given by
\begin{equation}\label{eq:local_benign_energy}
\|\bm v_\Gamma^{(i)}\|_{S_{B,\Gamma}^{(i)}}^2
=(\bm v_\Gamma^{(i)})^T S_\Gamma^{(i)}
\bm v_\Gamma^{(i)}
+\frac{\delta t}{2}\int_{\Gamma_{\mathrm m,i}}
|\bm v_\Gamma^{(i)}\cdot\bm\nu^{(i)}|^2.
\end{equation}
The bulk Schur complement couples the flux traces on all interface faces
of $D_i$. The second term contributes only on membrane faces and
vanishes when $\Gamma_{\mathrm m,i}=\varnothing$. 
After membrane elimination, the interface problem shares the left-hand-side operator of the condensed formulation~I \eqref{eq:darcysurf}, so the BDDC correction on the benign subspace can be interpreted through the corresponding two-field RT--BDDC system; only the right-hand sides differ (\cref{subsec:formulation_relations}).

\begin{lemma}\label{lem:map}
Suppose that \eqref{eq:trace_compatibility} holds and the dual space satisfies the no-net-flux condition \eqref{eq:fluxprimal}. Let
$(\bm v_\Gamma,\lambda)\in\widetilde{\bm V}_{\Gamma,B}$, then
\[(\widetilde R_{D,\Gamma}^T\bm v_\Gamma,\widetilde R_{D,\lambda,\Gamma}^T\lambda)\in \widehat{\bm V}_{\Gamma,B}.\]
\end{lemma}
\begin{proof}
The primal flux means agree on every membrane and artificial face.
Hence averaging preserves the total flux through each $D_i$, giving
$\widehat B_{\mathrm c\Gamma}\widetilde R_{D,\Gamma}^T\bm v_\Gamma=0$;
see \cite{Tu2005,zampini2017multilevel}.
Since the multiplier test space is broken, the second partially assembled
constraint holds separately on each $\Gamma_{\mathrm m,i}$.
By \eqref{eq:trace_compatibility}, one has
\begin{equation}\label{eq:map2}
\bm v_\Gamma^{(i)}\cdot\bm\nu^{(i)}
=\delta t^{-1}\lambda^{(i)}
\quad\text{on }\Gamma_{\mathrm m,i}.
\end{equation}
The flux and multiplier averages use identical orientations and weights
on each membrane face, so they preserve \eqref{eq:map2}. Therefore,
\begin{equation}\label{eq:map1}
\widehat M_{\Gamma\Gamma}\widetilde R_{D,\Gamma}^T\bm v_\Gamma
-\widehat N_{\lambda,\Gamma\Gamma}
\widetilde R_{D,\lambda,\Gamma}^T\lambda=0,
\end{equation}
which proves the second constraint.
\end{proof}

By \cref{lem:map}, weighted averaging preserves both benign constraints,
so PCG for the reduced correction system, started from zero, remains in
$\widehat X_B$ in exact arithmetic with exact local and coarse solves.
Following the standard benign-space BDDC framework \cite{Tu2005,LO2006},
$T:=P_{\mathrm{BDDC}}^{-1}\widehat S$ induces the operator
$T_B[\bm x]:=[T\bm x]$ on $\widehat X_B/\widehat Y$.
This operator is self-adjoint and positive definite in the inner product
\eqref{eq:benign_quotient}.

Following \cite{zampini2017multilevel}, we establish the local stability
estimate for components of partially assembled benign vectors.
Let $H:=\max_{0\leq i<N_s}\operatorname{diam}(D_i)$, let $h$ denote the
fine-mesh size, and let $R_F$ be the restriction from $\bm V_\Gamma^{(i)}$
to the degrees of freedom on $F\in\mathcal F_i$;
thus, $R_F^T$ denotes extension by zero to $\Gamma_i$. We use the notation
$\|\bm v\|_{S_{B,\Gamma}^{(i)}}^2:=\bm v^T S_{B,\Gamma}^{(i)}\bm v$. The mesh and subdomain regularity hypotheses stated in
\cref{subsec:space_decompositions} are used throughout the following estimates.
\begin{lemma}\label{lem:bound}
Let $(\bm v_\Gamma,\lambda)\in\widetilde{\bm V}_{\Gamma,B}$,
and let $\bm v^{(i)}\in\bm V_\Gamma^{(i)}$ denote its local flux component.
For every membrane or artificial face $F\in\mathcal F_i$, the following estimate holds:
\[
\|R_F^T R_F(\bm v^{(i)}-\bm v_{\Pi_F})\|_{S_{B,\Gamma}^{(i)}}^2
\leq C\left(1+\log\frac Hh\right)^2
\|\bm v^{(i)}\|_{S_{B,\Gamma}^{(i)}}^2,
\]
where $\bm v_{\Pi_F}$ is the coarse face-flux interpolant, whose
normal component on $F$ equals the mean of $\bm v^{(i)}\cdot\bm\nu^{(i)}$
on that face, and $C$ is independent of the time-step size $\delta t$.
\end{lemma}
\begin{proof}
For the bulk energy associated with $S_\Gamma^{(i)}$, we use the Darcy face
estimate of Zampini and Tu \cite[Lemma~4.7]{zampini2017multilevel}.
We estimate the additional membrane term in \eqref{eq:local_benign_energy}
separately. It vanishes for a trace supported on an artificial face,
and on a membrane face we bound it using the $L^2(F)$ projection onto constants.

Let $N_0(\partial D_i)$ denote the discrete scalar normal-trace space
with zero mean over $\partial D_i$. Extending the trace by zero to
$\partial D_i\setminus\Gamma_i$, the total-flux benign constraint gives
$\bm v^{(i)}\cdot\bm\nu^{(i)}\in N_0(\partial D_i)$.
Define the energy-minimizing extension
$\mathcal E_i:N_0(\partial D_i)\to\bm V^{(i)}$ by
\[
\mathcal E_i g_\Gamma
:=\operatorname*{arg\,min}_{\substack{\bm g\in\bm V^{(i)}\\
\bm g\cdot\bm\nu^{(i)}=g_\Gamma,\;\nabla\cdot\bm g=0}}
a_i(\bm g,\bm g).
\]
Let $\zeta_F$ be one on $F$ and zero on $\partial D_i\setminus F$.
The face interpolant preserves the mean flux on $F$, so the face-supported
trace difference also has zero mean. Set
\[
\bm w_F:=\mathcal E_i\!\left(
\zeta_F(\bm v^{(i)}-\bm v_{\Pi_F})\cdot\bm\nu^{(i)}\right),
\qquad
\bm w_{\bm v}:=\mathcal E_i(\bm v^{(i)}\cdot\bm\nu^{(i)}).
\]
On $\Gamma_{\mathrm m,i}$, define
$\chi_F:=\delta t\,\bm w_F\cdot\bm\nu^{(i)}$ and
$w_\lambda:=\delta t\,\bm v^{(i)}\cdot\bm\nu^{(i)}$.
The Schur energy identities give
\begin{equation}\label{eq:main1}
  \|R_F^T R_F(\bm v^{(i)}-\bm v_{\Pi_F})\|_{S_{B,\Gamma}^{(i)}}^2
  =a_i(\bm w_F,\bm w_F)+n_i(\chi_F,\chi_F),
\end{equation}
\[
\|\bm v^{(i)}\|_{S_{B,\Gamma}^{(i)}}^2
=a_i(\bm w_{\bm v},\bm w_{\bm v})+n_i(w_\lambda,w_\lambda).
\]
For either type of face, the Darcy estimate
\cite[Lemma~4.7]{zampini2017multilevel} gives
\begin{equation}\label{ineq:main2}
  a_i(\bm w_F,\bm w_F)\leq
  C\left(1+\log\frac{H}{h}\right)^2a_i(\bm w_{\bm v},\bm w_{\bm v}).
\end{equation}
If $F\subset\Gamma_{\mathrm a,i}$, the normal trace of $\bm w_F$ vanishes on
$\Gamma_{\mathrm m,i}$, so $\chi_F=0$ and the Darcy estimate alone proves
the assertion. If $F\subset\Gamma_{\mathrm m,i}$, the normal component of
$\bm v_{\Pi_F}$ is the face average of $\bm v^{(i)}\cdot\bm\nu^{(i)}$.
The $L^2(F)$ projection property yields
\begin{equation}\label{ineq:main3}
n_i(\chi_F,\chi_F)
=\frac{\delta t}{2}\int_F
|(\bm v^{(i)}-\bm v_{\Pi_F})\cdot\bm\nu^{(i)}|^2
\leq\frac{\delta t}{2}\int_F
|\bm v^{(i)}\cdot\bm\nu^{(i)}|^2
\leq n_i(w_\lambda,w_\lambda).
\end{equation}
Combining \eqref{eq:main1}, \eqref{ineq:main2}, and \eqref{ineq:main3}
proves the assertion for membrane faces as well.
\end{proof}

\begin{theorem}\label{thm:bddc_bound}
  Under the partition and mesh assumptions of
  \cref{subsec:space_decompositions} and the hypotheses of \cref{lem:map},
  the BDDC preconditioner for positive subdomainwise constant conductivities satisfies,
  on the benign quotient space $\widehat X_B/\widehat Y$,
  \begin{equation}
    \kappa_{\mathrm{eff}}(P_{\mathrm{BDDC}}^{-1}\widehat S)
    \leq C\left(1+\log\frac{H}{h}\right)^2.
  \end{equation}
The constant $C$ depends only on the mesh and computational-subdomain
regularity constants, including the uniform bound on the number of faces,
and is independent of $h$, $H$, $N_s$, $\delta t$, and the conductivity jumps.
\end{theorem}
\begin{proof}
By \cref{lem:map} and the standard BDDC bound for benign spaces
\cite{LO2006,zampini2017multilevel}, it suffices to estimate the squared
operator norm of $E_D:=\widetilde R_\Gamma\widetilde R_{D,\Gamma}^T$
with respect to the sum of local energies defined in \eqref{eq:local_benign_energy}.

Consider a shared face $F$. Let $g_i,g_j$ denote the flux traces, taken
with a consistent normal orientation, and define $r_k:=g_k-m_F$, where
$m_F$ stands for their common primal average. Set
$\alpha_k=(\kappa^{(k)})^{-1}$ and
$d_k=\delta_k^\dagger|_F=\alpha_k/(\alpha_i+\alpha_j)$.
The weighted average trace $g_*=d_i g_i+d_j g_j$ then satisfies
$g_i-g_*=d_j(r_i-r_j)$. For a zero-mean trace $r$ on $F$, let $|r|_{k,F}$ be the $L^2(D_k)$ norm
of its Darcy lifting from \cref{lem:bound}, with zero normal trace off $F$.
In Tu's geometric setting, the trace and lifting estimates
\cite[eq.~(2.4) and Lemmas~5.2 and~5.4]{Tu2005} give
$|r_j|_{i,F}\lesssim |r_j|_{j,F}$.
Since $d_j\leq 1$ and $\alpha_i d_j^2/\alpha_j=\alpha_i\alpha_j/(\alpha_i+\alpha_j)^2\leq 1/4$, the bulk energy associated with the facewise error satisfies
\[
 \alpha_i|g_i-g_*|_{i,F}^2
 \lesssim \alpha_i d_j^2(|r_i|_{i,F}^2+|r_j|_{j,F}^2)
 \leq \alpha_i|r_i|_{i,F}^2+\alpha_j|r_j|_{j,F}^2 .
\]
Applying \eqref{ineq:main2} on each subdomain and summing over faces
via the Cauchy–Schwarz inequality, noting that each subdomain touches
a uniformly bounded number of faces, we obtain the squared bulk norm bound
$C(1+\log(H/h))^2$ for $I-E_D$, and consequently also for $E_D$.
For more general partitions, we rely on the bulk averaging assumption
stated in \cref{subsec:space_decompositions}.

On a membrane face $F$, we have
\[
 \delta t\|g_*\|_{L^2(F)}^2
 \le \delta t\bigl(d_i\|g_i\|_{L^2(F)}^2+d_j\|g_j\|_{L^2(F)}^2\bigr)
 \le 2\,\frac{\delta t}{2}\bigl(\|g_i\|_{L^2(F)}^2+\|g_j\|_{L^2(F)}^2\bigr).
\]
Hence the membrane energy is amplified by a factor no larger than two.
Combining this estimate with the bulk energy bound inside
\eqref{eq:local_benign_energy} completes the proof.
\end{proof}

The bound in \cref{thm:bddc_bound} controls convergence in the
flux--membrane energy. In exact arithmetic, PCG generates a Krylov space
in $\widehat X_B$; the Lanczos tridiagonal formed from its recurrence
coefficients therefore provides Ritz estimates for $T_B$ on the generated
quotient Krylov space, not for the full indefinite matrix $\widehat S$.

\begin{remark}[Linear membrane conductance]\label{rem:linear_membrane_conductance}
The proposed method extends naturally to a linear membrane
conductance $I_{\mathrm{ion}}=g\lambda$ with constant $g\ge0$:
only the weight in $N_\lambda$ changes to $\delta t^{-1}+g$,
and the BDDC analysis carries over with the corresponding
membrane-energy weight $(\delta t^{-1}+g)^{-1}$.
\end{remark}

\begin{remark}[Deluxe scaling and adaptive coarse spaces]\label{rem:deluxe_adaptive}
The analysis in this section uses coefficient-dependent pointwise scaling.
Our BDDC method can also use the deluxe scaling and adaptive coarse spaces
of Zampini and Tu~\cite{zampini2017multilevel}, as illustrated by the monolayer experiments in
\cref{subsec:adaptive_multilevel_scalability}.
\end{remark}

\section{Numerical tests on BDDC}\label{sec:num}

In \crefrange{subsec:quasi_optimality}{subsec:three_dimensional_performance},
we use coefficient-dependent pointwise scaling; the monolayer experiments of
\cref{subsec:adaptive_multilevel_scalability} use deluxe scaling and adaptive coarse spaces.
For the manufactured-solution tests, we take $\Omega=(0,1)^d$, with $d=2$ except in
\cref{subsec:three_dimensional_performance}. The aggregate intracellular region and the extracellular compartment are given by
\[
\Omega_{\mathrm{in}}=(1/4,3/4)^d,\qquad
\Omega_0=\Omega\setminus\overline{\Omega}_{\mathrm{in}}.
\]
The entire domain is partitioned into a Cartesian array of $m^d$ computational subdomains, where $m$ is divisible by four. 
Each subdomain contained in $\Omega_{\mathrm{in}}$ corresponds to one physical cell, while $\Omega_0$ is divided into subdomains of identical size. 
Hence, in the notation of \cref{subsec:space_decompositions},
\[
N_s=m^d,\qquad N=(m/2)^d,\qquad N_e=N_s-N.
\]
The membrane equation and the multiplier $\lambda$ are assigned to cell--cell and cell--extracellular interfaces, 
whereas interfaces introduced within $\Omega_0$ are artificial and carry no membrane variable.

Finite element meshes are constructed using Gmsh and fitted to the computational partition. 
The tables report the Gmsh target mesh size $h_{\mathrm g}$. In the condition-number bound, $h$ is the actual maximum element diameter.
The subdomain edge length is $\ell=1/m$, so $H=\sqrt{d}\,\ell$.
In the weak-scalability test, we fix the nominal ratio $\ell/h_{\mathrm g}=6$.

All cells are assigned the same intracellular conductivity, $\kappa_1$. Unless otherwise stated, we take $\kappa_0=2$ and $\kappa_1=3$ 
as benchmark conductivities for the manufactured solution tests. 
In two dimensions, we use the manufactured solutions from \cref{sec:darcysurf}
with $F(t)=\exp t$ and restrict the intracellular potential to each cell.
The spatial profiles are defined in terms of
$\varphi(x,y)=\sin(\pi(x-y))$ and $\omega(x,y)=\sin(2\pi x)\sin(2\pi y)$.
The exact potentials and current densities are
\begin{equation}\label{eq:mms_bddc}
\begin{aligned}
p_0&=\varphi\cdot\exp t &&\text{in }\Omega_0,\\
p_i&=\Bigl(\frac{\kappa_0}{\kappa_1}\varphi+\omega\Bigr)\cdot\exp t
&&\text{in }\Omega_i,\quad i=1,\ldots,N,\\
\bm u_i&=-\kappa_i\nabla p_i &&\text{in }\Omega_i,\quad i=0,\ldots,N.
\end{aligned}
\end{equation}
In three dimensions, we use the same construction with
$\varphi(x,y,z)=\sin(\pi(x-y+z))$ and $\omega(x,y,z)=\sin(2\pi x)\sin(2\pi y)\sin(2\pi z)$.
Using the membrane orientations defined in \cref{sec:preliminaries}, the source terms are
$\lambda_{ij}=p_i-p_j$, $g_i=\nabla\cdot\bm u_i$, and
$f_{ij}=\bm u_i\cdot\bm\nu_i-\partial_t\lambda_{ij}$.
We impose the exact normal flux condition on $\partial\Omega$.  
The common intracellular profile yields $\lambda_{ij}=0$ across cell–cell interfaces, 
where the membrane equations and discrete multiplier variables are still retained.

The discretization employs $\mathbb{RT}_0\times\mathbb{P}_0\times\mathbb{P}_0$ elements and is implemented in Python within the FEniCS framework.
The resulting linear systems are solved using PETSc \cite{petsc}, with the BDDC preconditioner supplied by PCBDDC \cite{ZS2016}.
We use the option \texttt{-pc\_bddc\_benign\_trick} for benign subspace treatment and \texttt{-pc\_bddc\_nonetflux} to impose the no-net-flux constraint. 
We use \texttt{PCISSetSubdomainScalingFactor} with the local factor
$1/\kappa^{(i)}$ for pointwise scaling in the manufactured-solution tests
and enable deluxe scaling with \texttt{-pc\_bddc\_use\_deluxe\_scaling}
in the monolayer experiments of \cref{subsec:adaptive_multilevel_scalability}.
For nonzero volume sources, a compatible initial correction is computed prior to PCG; see \cite[Section~3.1]{Tu2005}.
We solve the interface systems by BDDC-preconditioned conjugate gradients (PCG).
In the manufactured-solution tests, we use a relative tolerance of $10^{-8}$
for the Euclidean norm of the preconditioned residual and report solver
statistics for the first time step of each parameter configuration.
With fixed mesh, conductivities, and time-step size, both the system matrix and the BDDC preconditioner do not change with the time level.
We let $N_{\mathrm{dof}}$ stand for the number of degrees of freedom and $\mathrm{it}$ for the PCG iteration count.
The extremal Ritz estimates $\lambda_{\min}$ and $\lambda_{\max}$ are extracted from the PCG/Lanczos tridiagonalization
\cite[Section~6.7.3]{saad2003}, and we define $\kappa_{\mathrm{est}}=\lambda_{\max}/\lambda_{\min}$.

\subsection{Quasi-optimality test}
\label{subsec:quasi_optimality}

We first examine mesh refinement for a fixed partition into
$20\times20$ computational subdomains. With $\delta t=0.005$, we refine
the mesh of $\Omega$ and report the results in
\Cref{tab:quasi_optimality}.

\begin{table}[htbp]
  \centering
  \caption{Mesh refinement for a fixed $20\times20$ subdomain
  partition, with $\delta t=0.005$.}
  \label{tab:quasi_optimality}
  \begin{tabular}{crrrrr}
    \toprule
    $h_{\mathrm g}^{-1}$ & $N_{\mathrm{dof}}$ & $\mathrm{it}$ & $\lambda_{\min}$ & $\lambda_{\max}$
      & $\kappa_{\mathrm{est}}$ \\
    \midrule
     32 & 18000& 8 & 1.0007 & 1.5669 & 1.5657 \\
     64 & 50000&11 & 1.0029 & 1.9960 & 1.9903 \\
     96 & 98000&12 & 1.0033 & 2.3217 & 2.3140 \\
    128 & 200000&13 & 1.0015 & 2.7059 & 2.7018 \\
    160 & 288000&13 & 1.0015 & 2.9163 & 2.9118 \\
    192 & 392000&14 & 1.0014 & 3.1062 & 3.1018 \\
    224 & 512000&14 & 1.0018 & 3.2739 & 3.2680 \\
    256 & 722000&15 & 1.0023 & 3.5041 & 3.4960 \\
    \bottomrule
  \end{tabular}
\end{table}

The smallest Ritz value remains close to one, while the largest Ritz value and the iteration count increase moderately under refinement.
The modest growth of the estimated condition number is consistent with the upper bound in \cref{thm:bddc_bound}.

\subsection{Weak scalability test}
\label{subsec:weak_scalability}

We increase the number of computational subdomains while keeping
$\ell/h_{\mathrm g}=6$, equivalently $h_{\mathrm g}^{-1}=6m$,
and $\delta t=0.005$, so that both the number of cells and the number
of extracellular subdomains grow with $m$ while the average number of degrees of
freedom per subdomain remains fixed; see \Cref{tab:weak_scalability}.

\begin{table}[htbp]
  \centering
  \caption{Weak scalability with fixed nominal resolution
  $\ell/h_{\mathrm g}=6$ and $\delta t=0.005$.
  The first column specifies the partition of the entire domain.}
  \label{tab:weak_scalability}
  \begin{tabular}{crrrrr}
    \toprule
    Partition & $N_{\mathrm{dof}}$ & $\mathrm{it}$ & $\lambda_{\min}$ & $\lambda_{\max}$
      & $\kappa_{\mathrm{est}}$ \\
    \midrule
    $8 \times 8 $ & 25920& 12 & 1.0006 & 2.4299 & 2.4285 \\
    $12\times 12$ & 58320&12 & 1.0015 & 2.5284 & 2.5246 \\
    $16\times 16$ & 103680&12 & 1.0022 & 2.5682 & 2.5627 \\
    $20\times 20$ & 162000&12 & 1.0027 & 2.5859 & 2.5790 \\
    $24\times 24$ & 233280&12 & 1.0031 & 2.5936 & 2.5856 \\
    $28\times 28$ & 317520& 12& 1.0032 & 2.6039 & 2.5955 \\
    $32\times 32$ & 414720&12 & 1.0034 & 2.6113 & 2.6026 \\
    \bottomrule
  \end{tabular}
\end{table}

As the number of subdomains increases, the iteration count remains unchanged. The smallest eigenvalue stays close to unity, whereas the largest eigenvalue and the estimated condition number increase only marginally and appear to plateau. These observations support Theorem \ref{thm:bddc_bound} within the tested range.

\subsection{Dependence on the time-step size} \label{subsec:time_step_dependence}
We next vary the time-step size while keeping the $20\times20$ subdomain partition and the target mesh size fixed at $h_{\mathrm g}=1/192$. 
The results for $\delta t$ ranging from $10^{-6}$ to $0.05$ are reported in \Cref{tab:time_step_dependence}.
\begin{table}[htbp]
  \centering
  \caption{Time-step dependence for a fixed $20\times20$ subdomain
  partition, with $h_{\mathrm g}=1/192$ and $N_{\mathrm{dof}}=392000$.}
  \label{tab:time_step_dependence}
  \begin{tabular}{crrrr}
    \toprule
    $\delta t$ & $\mathrm{it}$ & $\lambda_{\min}$ & $\lambda_{\max}$
      & $\kappa_{\mathrm{est}}$ \\
    \midrule
    $10^{-6}$ & 13 & 1.0010 & 3.1763 & 3.1732 \\
    $10^{-5}$ & 13 & 1.0010 & 3.1757 & 3.1726 \\
    $10^{-4}$ & 13 & 1.0010 & 3.1713 & 3.1683 \\
    $10^{-3}$ & 13 & 1.0010 & 3.1542 & 3.1509 \\
    0.005 &14 & 1.0014 & 3.1062 & 3.1018 \\
    0.010 &  14 & 1.0019 & 3.0967 & 3.0908 \\
    0.050 &  14 & 1.0030 & 3.0807 & 3.0715 \\
    \bottomrule
  \end{tabular}
\end{table}

Throughout the test, the iteration counts and estimated condition numbers remain within a narrow range. In particular, 
the results obtained for the smallest time steps show no deterioration as $\delta t$ is further reduced, 
which is consistent with the time-step-independent bound in \cref{thm:bddc_bound}.

\subsection{Robustness with respect to coefficient contrast}\label{subsec:coefficient_robustness}

Conductivity contrasts are examined in both directions using a fixed $20\times20$ subdomain partition, $h_{\mathrm g}=1/192$, and $\delta t=0.005$. 
In \Cref{tab:coefficient_robustness}, either $\kappa_0=2$ is held fixed while the intracellular conductivity $\kappa_1$ is decreased (left), or 
$\kappa_1=3$ is held fixed while the extracellular conductivity $\kappa_0$ is decreased (right). 
In each case, the varying conductivity spans $10^{-1}$ to $10^{-6}$, and the manufactured solution and source terms employ the corresponding coefficient values.

\begin{table}[htbp]
  \centering
  \caption{Two-dimensional conductivity-contrast tests using a $20\times20$
  subdomain partition, $h_{\mathrm g}=1/192$, $\delta t=0.005$, and
  $N_{\mathrm{dof}}=392000$. Left: fixed $\kappa_0=2$ and varying $\kappa_1$.
  Right: fixed $\kappa_1=3$ and varying $\kappa_0$.}
  \label{tab:coefficient_robustness}
  \small
  \setlength{\tabcolsep}{4.5pt}
  \begin{tabular}{c rrrr c rrrr}
    \toprule
    & \multicolumn{4}{c}{$\kappa_0=2$, varying $\kappa_1$} & & \multicolumn{4}{c}{$\kappa_1=3$, varying $\kappa_0$}\\
    \cmidrule(lr){2-5}\cmidrule(lr){7-10}
    Varied $\kappa$ & $\mathrm{it}$ & $\lambda_{\min}$ & $\lambda_{\max}$ & $\kappa_{\mathrm{est}}$
    & & $\mathrm{it}$ & $\lambda_{\min}$ & $\lambda_{\max}$ & $\kappa_{\mathrm{est}}$ \\
    \midrule
    $10^{-1}$ & 14 & 1.0014 & 3.1866 & 3.1824 & & 14 & 1.0024 & 3.1623 & 3.1546 \\
    $10^{-2}$ & 13 & 1.0009 & 3.2038 & 3.2009 & & 15 & 1.0044 & 3.1668 & 3.1528 \\
    $10^{-3}$ & 13 & 1.0007 & 3.2059 & 3.2036 & & 15 & 1.0082 & 3.1667 & 3.1408 \\
    $10^{-4}$ & 12 & 1.0007 & 3.2062 & 3.2038 & & 15 & 1.0089 & 3.1658 & 3.1379 \\
    $10^{-5}$ & 12 & 1.0007 & 3.2062 & 3.2039 & & 15 & 1.0089 & 3.1623 & 3.1344 \\
    $10^{-6}$ & 12 & 1.0007 & 3.2062 & 3.2039 & & 16 & 1.0087 & 3.1620 & 3.1346 \\
    \bottomrule
  \end{tabular}
\end{table}

In both tests, the smallest eigenvalue remains close to unity, and the estimated condition number and the iteration count change only 
slightly as the conductivity contrast increases, indicating robustness with respect to large conductivity contrasts in either direction.

\subsection{3D performance}
\label{subsec:three_dimensional_performance}

We also test mesh refinement in three dimensions using  the manufactured solution specified above. We fix the partition into
$8\times8\times8$ computational subdomains and set $\delta t=0.005$. 
The results are reported in \Cref{tab:3d_mesh_refinement}.

\begin{table}[htbp]
  \centering
  \caption{Three-dimensional mesh refinement for a fixed
  $8\times8\times8$ subdomain partition, with $\delta t=0.005$.}
  \label{tab:3d_mesh_refinement}
  \begin{tabular}{crrrrr}
    \toprule
    $h_{\mathrm g}^{-1}$ & $N_{\mathrm{dof}}$ & $\mathrm{it}$ & $\lambda_{\min}$ & $\lambda_{\max}$
      & $\kappa_{\mathrm{est}}$ \\
    \midrule
    8  & 72960 & 14 & 1.0021 & 2.7730 & 2.7672 \\
    12 & 247104& 15 & 1.0023 & 3.3751 & 3.3674 \\
    16 & 449008& 16 & 1.0024 & 3.6929 & 3.6842 \\
    20 & 928944& 17 & 1.0026 & 4.0874 & 4.0769 \\
    24 &1666544& 18 & 1.0024 & 4.4183 & 4.4075 \\
    28 &2717104& 18 & 1.0026 & 4.7061 & 4.6939 \\
    32 &3151680& 19 & 1.0023 & 4.7972 & 4.7861 \\
    \bottomrule
  \end{tabular}
\end{table}

Consistent with the two-dimensional trend, the smallest eigenvalue remains close to unity, whereas the largest eigenvalue, 
the estimated condition number, and the iteration count increase moderately under mesh refinement. 
The preconditioner therefore retains its favorable dependence on mesh resolution for the three-dimensional configuration considered here.

\subsection{Weak scalability with adaptive and multilevel BDDC}
\label{subsec:adaptive_multilevel_scalability}

\begin{figure}[htbp]
  \centering
  \includegraphics[width=0.48\textwidth]{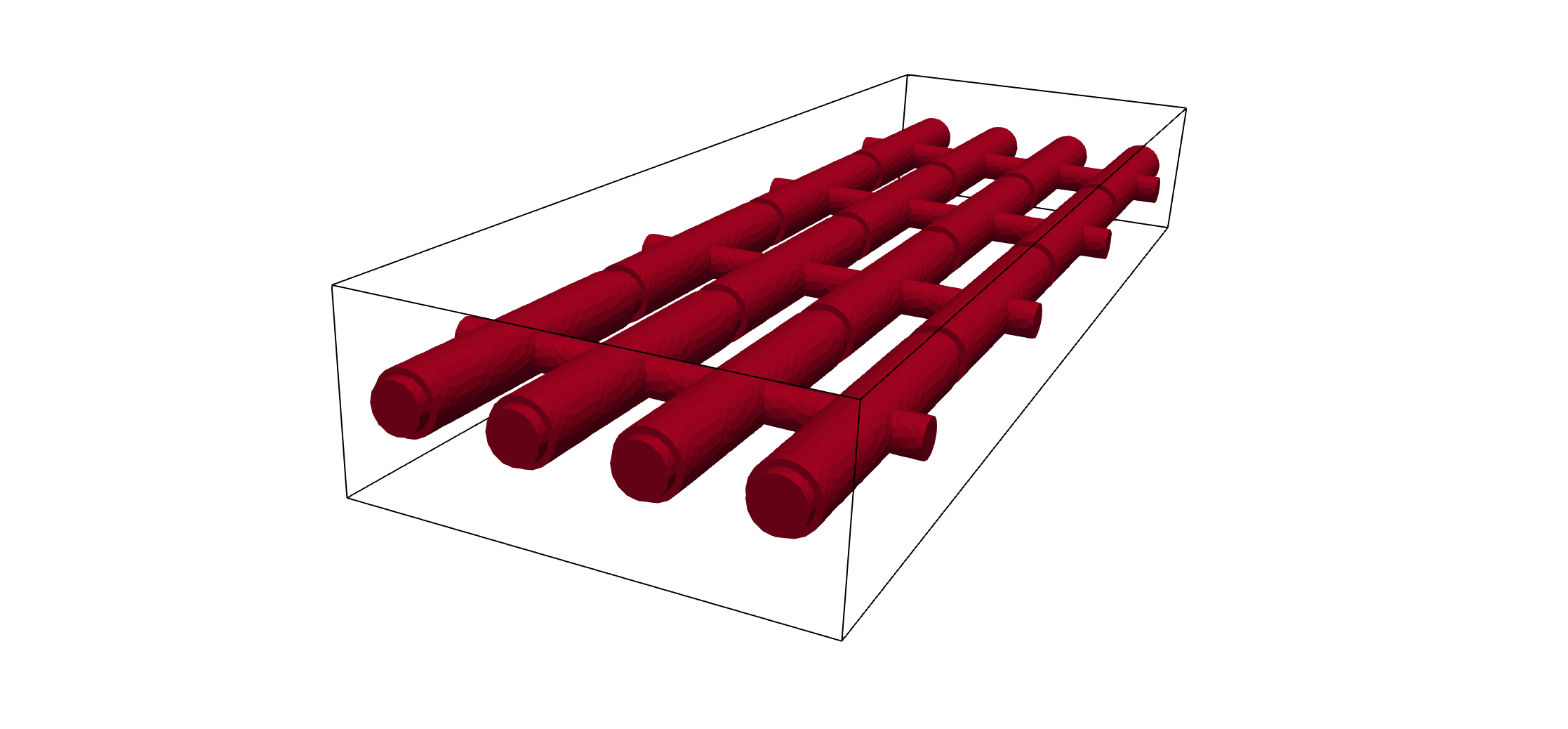}\hfill
  \includegraphics[width=0.48\textwidth]{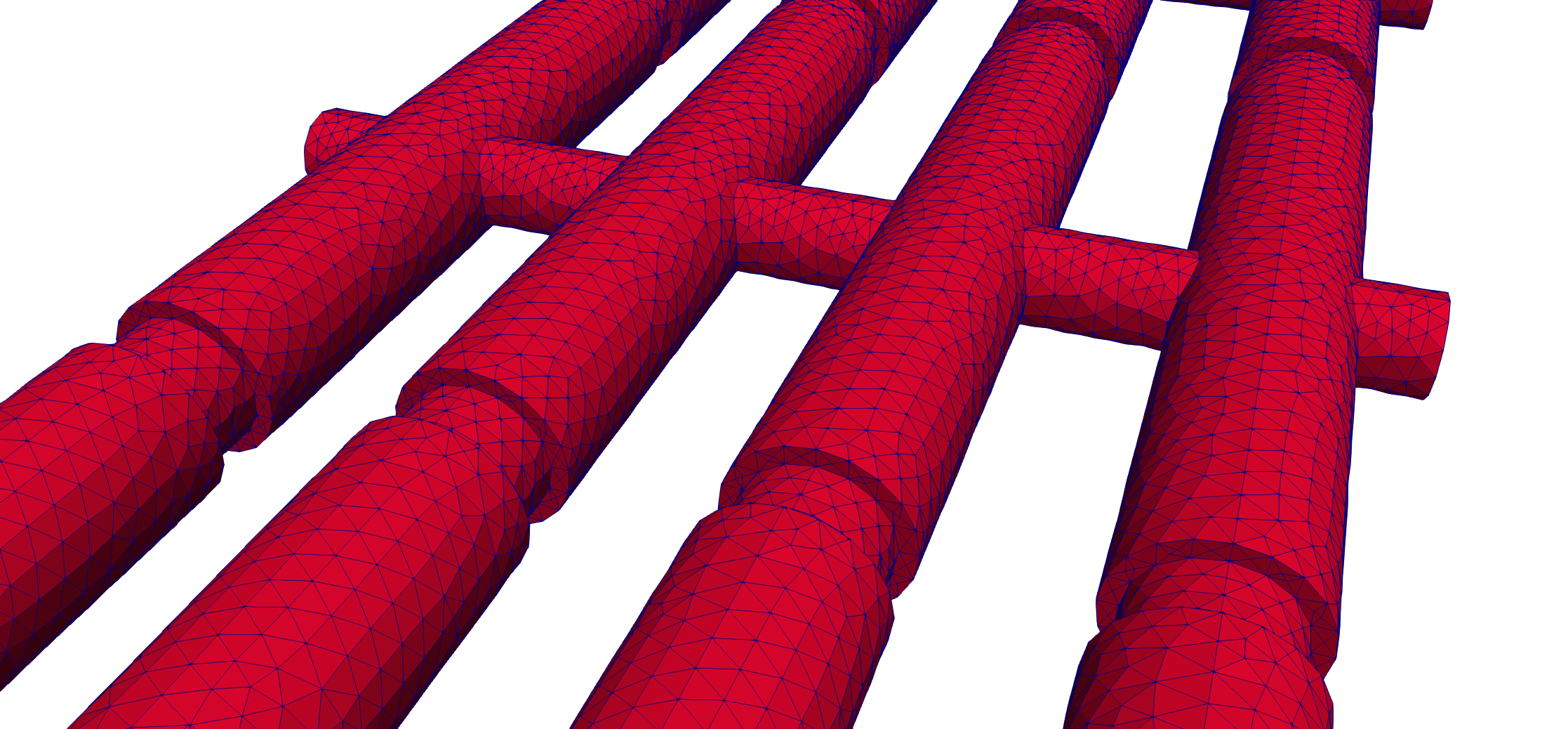}
  \caption{Synthetic three-dimensional cell monolayer employed for the weak-scalability study. 
  The left panel displays a $4\times4$ cell array embedded within the extracellular domain,  and the right panel shows a detail of the surface mesh.}
  \label{fig:monolayer_geometry}
\end{figure}

We study weak scaling on a synthetic monolayer of three-dimensional
rod-shaped cells approximately $100\,\mu\mathrm{m}$ long. The target
spatial resolution is $3\,\mu\mathrm{m}$. In this test, we replicate the mesh of a
single cell and its surrounding extracellular region in two in-plane
directions and stitch the copies together. The mesh partitioner ParMETIS divides the resulting array independently of the cell boundaries.
Each MPI process owns one subdomain, which may contain both intracellular
and extracellular elements. The smallest problem is a $2\times2$ array, with approximately $7.0\times10^5$
degrees of freedom on 16 MPI processes, while the largest problem considered is a $64\times64$ array of cells which has
approximately $7.22\times10^8$ degrees of freedom and is run on 16384 MPI processes. Both configurations
correspond to about $4.4\times10^4$ degrees of freedom per process on average. \Cref{fig:monolayer_geometry}
shows the $4\times4$ array and the mesh details. 
The experiments were run on the Shaheen~III supercomputer at KAUST. 

For facetwise constant membrane potentials, $N_\lambda$ is diagonal.
Eliminating the membrane unknowns locally in \eqref{eq:lm} gives the
flux block $A+M^TN_\lambda^{-1}M$ for benign-subspace BDDC.
In these tests, we use deluxe scaling to construct the adaptive coarse spaces efficiently.
Local generalized eigenvalue problems on the subdomain faces select additional primal constraints
compatible with the no-net-flux condition \cite{zampini2017multilevel}.
In the plot legends, numerical labels denote the adaptive threshold $\tau\in\{2,3,5,10\}$, while the suffix \texttt{3lev} marks three-level runs. The three-level setup adopts two Chebyshev iterations and an adaptive threshold of 5 for the generation of the coarsest level, which is always solved with the direct solver MUMPS.

\begin{figure}[htbp]
  \centering
  \includegraphics[width=0.43\textwidth]{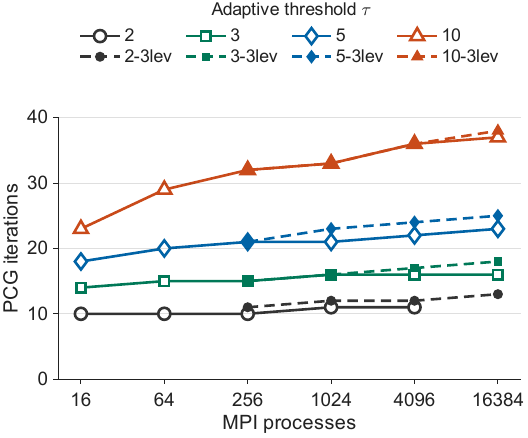}\hfill
  \includegraphics[width=0.43\textwidth]{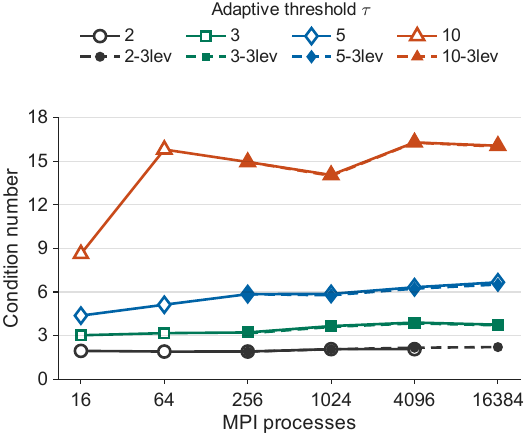}
  \par\medskip
  \includegraphics[width=0.43\textwidth]{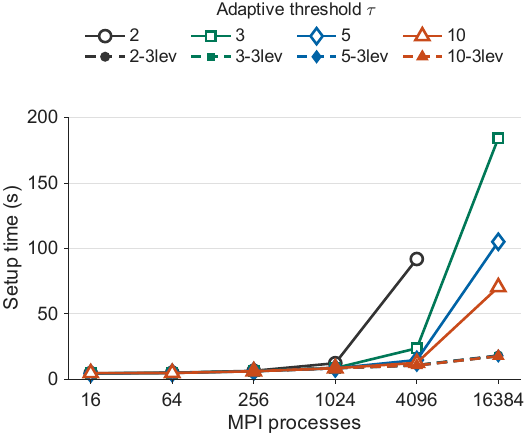}\hfill
  \includegraphics[width=0.43\textwidth]{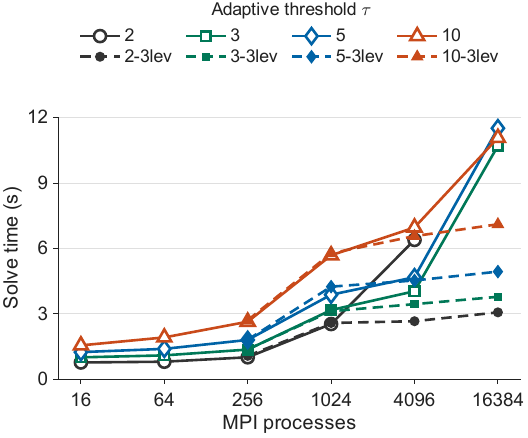}
  \caption{Weak scalability of adaptive BDDC for the synthetic cell monolayer. The panels show PCG iterations (top left), 
  estimated condition numbers (top right), setup times (bottom left), and solve times (bottom right) versus the number of MPI processes. 
  Legend entries indicate the adaptive threshold; the suffix \texttt{3lev} denotes three-level BDDC, whereas entries without this suffix correspond to two-level BDDC.}
  \label{fig:bddc}
\end{figure}

\Cref{fig:bddc} reports iteration counts, estimated condition numbers, setup times, and solve times. Reducing the adaptive 
threshold decreases both the iteration count and the estimated condition number, which remains of the same order as the threshold. 
Three-level BDDC achieves convergence comparable to that of the two-level method. At larger process counts, the three-level variants 
exhibit substantially lower setup and solve times, demonstrating the benefit of a multilevel coarse solve as the global coarse problem grows.

\section{Conclusions}
We compared three mixed finite element formulations of the EMI model.
With a compatible initial flux, formulation~II produces the same discrete bulk
flux and potential as formulation~III at every time step. For the three-field
formulation, we developed a BDDC preconditioner and established a
time-step-independent bound on its effective condition number. Numerical
experiments in two and three dimensions demonstrated its effectiveness.

\textbf{Declaration of AI usage} 
In the course of preparing this work, the author Hanyu Chu used the current model from OpenAI (GPT 6 Astra) to assist with manuscript writing and FEniCS code debugging. Following the use of this tool, all authors thoroughly reviewed and revised the content and code as needed, taking full responsibility for the final version of the publication.

\textbf{Acknowledgements} 
We are thankful for the computing resources of the Supercomputing Laboratory at King
Abdullah University of Science and Technology and, in particular, the Shaheen~III supercomputer.

\bibliographystyle{siamplain}
\bibliography{mybibfile}

\end{document}